\documentclass[a4paper]{amsart}
\usepackage{amssymb,mathrsfs,tensor,braket,color, appendix,cancel}
\usepackage[colorlinks=true,linkcolor=blue,citecolor=blue,urlcolor=blue]{hyperref}

\title[Variation of characteristic numbers]%
{Variation of characteristic numbers of\\ strictly pseudoconvex domains}

\author{Kengo Hirachi}
\address{Graduate School of Mathematical Sciences, The University of Tokyo,
3-8-1 Komaba, Meguro, Tokyo 153-8914, Japan}
\email{hirachi@ms.u-tokyo.ac.jp}



\numberwithin{equation}{section}

\newtheorem{lem}{Lemma}[section]

\newtheorem{theorem}[lem]{Theorem}
\newtheorem{prop}[lem]{Proposition}
\newtheorem{cor}[lem]{Corollary}

\theoremstyle{definition}
\newtheorem{defn}[lem]{Definition}
\newtheorem{rem}[lem]{Remark}

\newcommand{\calE}{\mathcal{E}}

\newcommand{\calI}{\mathcal{I}}

\newcommand{\calN}{\mathcal{N}}
\newcommand{\calO}{\mathcal{O}}

\newcommand{\calV}{\mathcal{V}}

\newcommand{\bC}{\mathbb{C}}

\newcommand{\bR}{\mathbb{R}}

\newcommand{\bZ}{\mathbb{Z}}

\newcommand{\gl}{\mathfrak{gl}}

\newcommand{\bfr}{{\boldsymbol{r}}}
\newcommand{\bfrho}{{\boldsymbol{\rho}}}

\renewcommand{\Re}{\operatorname{Re}}

\DeclareMathOperator{\Ric}{Ric}

\DeclareMathOperator{\tr}{tr}

\DeclareMathOperator{\lp}{lp}
\DeclareMathOperator{\fp}{fp}

\DeclareMathOperator{\re}{Re}
\DeclareMathOperator{\im}{Im}
\newcommand{\End}{\operatorname{End}}

\newcommand{\widet}{\widetilde}
\newcommand{\wf}{\widet f\,}
\newcommand{\wE}{\widet\calE}

\newcommand{\conj}{\overline}

\newcommand{\ol}{\overline}

\newcommand{\pa}{\partial}

\renewcommand{\th}{\theta}

\newcommand{\CR}{\lrcorner\,}
\newcommand{\vol}{dv}

\newcommand{\Fp}{F'\!{}}
\newcommand{\lint}{\lp\!\!\int}

\newcommand{\iprod}{\mathbin{\lrcorner}}

\newcommand{\arxiv}[1]{\href{https://arxiv.org/abs/#1}{\texttt{arXiv:#1}}}
\newcommand{\doi}[1]{\href{https://doi.org/#1}{\texttt{doi:\detokenize{#1}}}}
\begin{document}

\begin{abstract}
  Using Fefferman's ambient metric, we derive a first variation formula for
  renormalized characteristic numbers of strictly pseudoconvex domains
  with pseudo-Einstein boundary.  For deformations of the unit ball,
  we prove Takeuchi's conjecture that the Burns--Epstein invariant
  is a universal linear combination of generalized total $Q$-prime
  curvatures.  In dimension 7, we show that the characteristic number
  of $c_2^2$ is not such a linear combination.
\end{abstract}
\maketitle

\section{Introduction}

Burns and Epstein \cite{BE2} introduced characteristic numbers of a
bounded strictly pseudoconvex domain $\Omega$ in $\bC^{n+1}$.
They integrated invariant polynomials in the Bochner tensor of the complete
K\"ahler--Einstein metric.  For the top Chern form, the characteristic
number is the Euler characteristic of $\Omega$ plus a global CR
invariant $\mu(M)$ of the boundary $M=\pa\Omega$, now called the
Burns--Epstein invariant.  The characteristic forms of the metric
itself contain additional terms with powers of the K\"ahler form.
The integrals of these terms generally diverge.  Their finite parts
give Marugame's global CR invariants \cite{M21}, which Takeuchi
\cite{Take23} expressed as the integrals of generalized $Q$-prime
curvatures.  Takeuchi \cite{Take24} conjectured that $\mu(M)$ is a
universal linear combination of these invariants.

In this paper, we derive a first variation formula for all these
integrals under deformations of $\Omega$ in terms of Fefferman's
ambient metric.  It extends the formula of \cite{HMM} for the total
$Q$-prime curvature.  As an application, we find an explicit linear
combination of Marugame's invariants that has the same first variation
as $\mu(M)$.  The two agree for the unit ball, which proves Takeuchi's
conjecture for domains obtained by deforming the ball.  When $M$ has
dimension 7, we show that the characteristic number of $c_2^2$ is not a
universal linear combination of Marugame's invariants, even up to a
constant.

To state the results, let us start with the definition of the
characteristic numbers.
Let $\Omega\Subset X$ be a smoothly bounded strictly pseudoconvex domain
in a complex manifold of dimension $n+1\geq2$, and set $M=\pa\Omega$.
Suppose first that $X$ is Stein.  Let $g$ be the complete Cheng--Yau
metric~\cite{ChengYau} with Einstein constant $-(n+2)$, K\"ahler form
$\omega$ and curvature $R$.  For a homogeneous Ad-invariant polynomial
$F$ of degree $n+1$ on $\gl(n+1,\bC)$, the characteristic integral
$\int_\Omega F(R)$ generally diverges.

Following Burns and Epstein~\cite{BE2}, we decompose $F(R)$ according
to the possible orders of divergence of its integral.
Write $R=W+K$, where $W$ is the Bochner tensor, the totally
trace-free part of $R$, and
$K_{a\vphantom{\ol d}}{}^b{}_{c\ol d}
=-\delta_{a\vphantom{\ol d}}{}^b g_{c\ol d}
-\delta_{c\vphantom{\ol d}}{}^b g_{a\ol d}$.
Express $F$ as a polynomial in the traces $\tau_j(A)=\tr((iA)^j)$, $j\geq1$.
The forms $K$ and $W$ satisfy
\[
 iK\wedge W=W\wedge iK=-\omega\wedge W,\qquad
 \tau_j(K)=(n+2)(-\omega)^j.
\]
We expand $F(W+K)$ in powers of $\omega$ as
\[
 F(R)=F(W)+\sum_{k=0}^{n}\omega^{n+1-k}\wedge F_k(W).
\]
Each $F_k$ is determined by $F$ and is homogeneous of degree $k$.
For the Cheng--Yau metric, $\tau_1(W)=0$ and
every monomial containing $\tau_1$ vanishes at $W$.  We take each $F_k$ to be
\emph{$\tau_1$-free}, that is, a polynomial in $\tau_2,\tau_3,\ldots$.

As an $\End(T^{1,0}X)$-valued $(1,1)$-form, $W$ is continuous up to
the boundary $M$.  Burns and Epstein \cite[p.~30 and (2.37)]{BE2}
called the convergent integral
\begin{equation}\label{definition-BE-characteristic-number}
 \calI_F(\Omega)=\int_\Omega F(W)
\end{equation}
a \emph{characteristic number} of $\Omega$.
The integrals of $\omega^{n+1-k}\wedge F_k(W)$ generally diverge.
To renormalize them we use a defining function obtained from
Fefferman's \emph{ambient metric}.

For this construction $X$ may be any complex manifold.
Let $K_X$ be its canonical bundle, let
$\pi\colon\widet X=K_X\setminus\{0\}\to X$ be the bundle projection,
and set $\calN=\pi^{-1}(M)$.  The ambient metric is a Lorentz--K\"ahler
metric $\widet g$ near $\calN$ whose K\"ahler form and Ricci tensor satisfy
\[
 \widet\omega=dd^c\bfr,\qquad \Ric(\widet g)=O(\bfr^n).
\]
Here $d^c=\tfrac{i}{2}(\pa-\bar\pa)$.  The Fefferman defining function
$\bfr$ for $\calN$ has the boundary normalization of
Proposition~\ref{MA-prop} and is homogeneous of weight $1$, that is,
$\bfr(\lambda^{n+2}\zeta)=|\lambda|^2\bfr(\zeta)$ for $\lambda\in\bC^*$.

Assume that $K_X$ admits a flat Hermitian metric $\widet h$ on an
inner collar of $M$.  Viewing $\widet h$ as the squared norm on $K_X$,
we obtain a smooth defining function $r$ for $M$ and a contact form
$\theta$ on $M$ by
\[
 \pi^*r=\bfr\,\widet h^{-1/(n+2)},\qquad \theta=d^cr|_{TM}.
\]
We call a contact form obtained in this way \emph{pseudo-Einstein}.
See Section~\ref{sec-ambient-metric} for equivalent characterizations.

For the metric with K\"ahler form $\omega=dd^c\log r$ near $M$,
$W=R-K$ is the $(1,1)$ part of the curvature of the Burns--Epstein
renormalized connection.  If $\widet R$ denotes the curvature of
$\widet g$, then over the inner collar we have
\[
 \pi^*\omega=dd^c\log\bfr,\qquad \pi^*F(W)=F(\widet R)
\]
for every trace polynomial $F$.  The connection is smooth up to $M$.
We extend $r$ positively to $\Omega$ and the connection smoothly to
$T^{1,0}X$ over $\ol\Omega$, keeping its $(0,1)$ part equal to $\bar\pa$.
We retain the notation $\omega$ and $W$ in the interior.

Put $\Omega^\epsilon=\{r>\epsilon\}$.
A differential form $\alpha$ on $\Omega$ has \emph{at most pole-type
singularities} along $M$ if $r^m\alpha$ extends smoothly to $\ol\Omega$
for some integer $m\geq0$.  For such a form of top degree we have
\[
 \int_{\Omega^\epsilon}\alpha
 =\sum_{j=1}^N a_j\epsilon^{-j}+b\log\epsilon+a_0+o(1)
 \quad(\epsilon\downarrow0).
\]
Whenever the cutoff integral has this expansion, we write
$\fp_r\int_\Omega\alpha=a_0$ for its \emph{finite part} and
$\lint_\Omega\alpha=b$ for its logarithmic coefficient.
The finite part generally depends on $r$.
For a general invariant polynomial $F$ of homogeneous degree $k\leq n+1$,
we define the \emph{renormalized characteristic number}
\begin{equation}\label{definition-renormalized-integral-IF}
 \calI_F(\Omega)=\fp\int_\Omega\omega^{n+1-k}\wedge F(W).
\end{equation}
Here we omit the subscript $r$ because the right-hand side is
independent of $r$, $\theta$ and the interior extensions
(see Section~\ref{subsec-fp-lp}).

In the Stein case, the Cheng--Yau metric gives the same value in
\eqref{definition-renormalized-integral-IF}; see \cite[\S4.4]{M21} and
Section~\ref{subsec-fp-lp}.  In particular, when $k=n+1$, this agrees
with \eqref{definition-BE-characteristic-number}.  For $k\leq n$, the
numbers $\calI_F(\Omega)$ give, up to normalization, the global CR
invariants of Marugame \cite{M21}, which are the integrals over $M$ of
the generalized $Q$-prime curvatures of Takeuchi \cite{Take23}
(see \eqref{total-Q-prime-finite-part}).

How do these integrals change when $M$ moves?  For $F=1$, the first
variation was computed in \cite{HMM} in terms of the obstruction
function.  We give a single formula for the first variations of the
other $\calI_F$ in terms of Fefferman's ambient metric.

We compute the variation of $\calI_F$ for nonconstant
$\tau_1$-free polynomials $F$.  Let $\widet\Lambda$ be the adjoint
of $\widet\omega\wedge$.
For $T\in\gl(n+2,\bC)$, we use the same trace polynomial $F$ and define
the matrix $F'(T)$ by
\[
 \pa_s F(T+sY)\big|_{s=0}=iY_A{}^B F'_B{}^A(T)
\]
for all $Y\in\gl(n+2,\bC)$, with matrix indices $A,B$ summed from $0$
to $n+1$.

\begin{theorem}\label{thm-introduction-generalized-variation}
 Let $\Omega_t\Subset X$, with $\Omega_0=\Omega$, be a smooth family
 of strictly pseudoconvex domains such that each $\pa\Omega_t$ admits
 a pseudo-Einstein contact form.  Choose a smooth family of homogeneous
 Fefferman defining functions $\bfr_t$.  For any $\tau_1$-free
 homogeneous $F$ of degree $2\leq k\leq n+1$, we have
 \begin{equation}\label{introduction-generalized-variation}
  \left.\frac{d}{dt}\right|_{t=0}\calI_F(\Omega_t)
  =\frac{1}{n!(n+2)!}\int_M\dot\bfr\,\calV_F,
 \end{equation}
 where
 \begin{equation}\label{introduction-generalized-density}
  \calV_F=\widet\Delta^{n-k+2}\widet\Lambda^{k-1}
  \left(\widet\Lambda F+\widet\Delta F'_A{}^A
       -k\widet\nabla^B{}_A F'_B{}^A\right)\Big|_{\calN}.
 \end{equation}
 Here $\widet\nabla$ and $\widet\Delta$ are the Levi--Civita connection
 and Laplacian of $\widet g$, and $F,F'$ are evaluated at $\widet R$.
 On $\calN$,
 $\dot\bfr=\pa_t\bfr_t|_{t=0}\in\calE(1)$ and $\calV_F\in\calE(-n-2)$,
 so their product has weight $-n-1$.  It is integrated over $M$
 against $\theta\wedge(d\theta)^n$, and the integral does not depend on
 the choice of the pseudo-Einstein contact form $\theta$.
\end{theorem}

For $n\geq2$, if $M$ admits a pseudo-Einstein contact form, then so
does $M_t=\pa\Omega_t$ for small $|t|$ by Takeuchi \cite[Cor.~1.2]{Take19}.

Terms divisible by $\tau_1$ have zero first variation
(Proposition~\ref{prop:tau-one-vanishing}), so for general homogeneous
$F$ of degree $2\leq k\leq n+1$ the density in
\eqref{introduction-generalized-variation} is $\calV_{F(0,\tau_2,\ldots)}$.

For $F=1$, \eqref{introduction-generalized-variation} holds with
\[
 \calV_1=((n+2)!)^2\,\calO,
\]
where $\calO$ is Graham's obstruction function~\cite{Gr2} with the
normalization of Proposition~\ref{MA-prop}
(see \cite[(1.8)]{HMM} and Remark~\ref{rem:volume-variation}).

As an application of Theorem~\ref{thm-introduction-generalized-variation},
we consider the renormalized integral
\[
 \mathcal C(\Omega)=\fp_r\int_\Omega(-2\pi)^{-n-1}\det(\omega I-iW),
\]
where $I$ is the identity endomorphism.  The integrand can also be
written as the top Chern form $c_{n+1}$ of a connection on
$T^{1,0}\Omega$ (see Remark~\ref{rem:takeuchi-domain-manifold}).
The independence of $\mathcal C(\Omega)$ from $r$ follows from the expansion
\[
 \mathcal C(\Omega)=\sum_{j=0}^{n+1}\calI_{\widehat c_j}(\Omega),
 \qquad \widehat c_j=(-2\pi)^{j-n-1}c_j.
\]
Since $\widehat c_1=-\widehat c_0\tau_1$, Proposition~\ref{prop:tau-one-vanishing} gives
$\calI_{\widehat c_1}=0$ and $\calV_{\widehat c_1}=0$.
As we recall below, the term of degree $n+1$ is the Euler characteristic
of $\Omega$ plus the Burns--Epstein invariant of $M$, and the terms of
lower degree are Marugame's invariants.  The following theorem shows
that the first variations of these terms cancel.

\begin{theorem}\label{thm-takeuchi-domain}
 For every family $\{\Omega_t\}_t$ as in
 Theorem~\ref{thm-introduction-generalized-variation}, we have
 \begin{equation}\label{homogenized-chern-variation}
  \frac{d}{dt}\mathcal C(\Omega_t)=0.
 \end{equation}
 Moreover, the first-variation densities satisfy
 \begin{equation}\label{top-chern-density-relation}
  \sum_{j=0}^{n+1}\calV_{\widehat c_j}=0\quad\text{on }M.
 \end{equation}
\end{theorem}

Let us now express $\mathcal C(\Omega)-\chi(\Omega)$ in terms of CR
invariants of $M$.  The term of degree $n+1$ in $\mathcal C(\Omega)$ is
given by the renormalized Chern--Gauss--Bonnet formula
\[
 \calI_{\widehat c_{n+1}}(\Omega)=\calI_{c_{n+1}}(\Omega)
 =\chi(\Omega)+\mu(M),
\]
where $\mu(M)$ is the Burns--Epstein invariant.  Burns and Epstein
\cite{BE2} proved this formula for domains in $\bC^{n+1}$.
Marugame \cite[Thms.~1 and~2]{M16} extended it to domains with
pseudo-Einstein boundary in any complex manifold and expressed
$\mu(M)$ as the integral of a local pseudohermitian invariant.

For the terms of lower degree, Takeuchi's formula
\cite[Thm.~1.1]{Take23} reads, in our normalization,
\begin{equation}\label{total-Q-prime-finite-part}
 \calI_F(\Omega)=\int_MQ'_F
\end{equation}
for $F$ of degree $k\leq n$.  Here $Q'_F$ is a constant multiple of
the generalized $Q$-prime curvature of \cite{Take23}, and the constant
is fixed by the ambient formula \eqref{introduction-ambient-Q-prime}
below (see Remark~\ref{rem-Q-prime-normalization}).  For $F=1$,
$Q'_1$ is a constant multiple of the $Q$-prime curvature introduced
by Case and Yang \cite{CaY}.  Its ambient construction was given in
\cite{H2,H3} and its relation to the renormalized volume in \cite{HMM}.

Takeuchi \cite[Conj.~7.1]{Take24} conjectured that $\mu(M)$ is a
universal linear combination of Marugame's invariants.  Combining the
Chern--Gauss--Bonnet formula with \eqref{total-Q-prime-finite-part}, we get
\[
 \mu(M)+\sum_{j=0}^n\int_M Q'_{\widehat c_j}
 =\mathcal C(\Omega)-\chi(\Omega).
\]
The right-hand side is constant along every family in
Theorem~\ref{thm-takeuchi-domain}.  Thus $\mu(M)$ and
$-\sum_{j=0}^n\int_M Q'_{\widehat c_j}$ have the same first variation.

For the unit ball $B$ in $\bC^{n+1}$, radial integration with
$r=1-|z|^2$ and $W=0$ gives $\mathcal C(B)=\chi(B)=1$.  Since the
canonical bundle of $\bC^{n+1}$ has a flat Hermitian metric,
Theorem~\ref{thm-takeuchi-domain} applies to every smooth family of
strictly pseudoconvex domains in $\bC^{n+1}$.  Thus we obtain the
following.

\begin{cor}\label{cor:takeuchi-ball}
 Let $\Omega_t\Subset\bC^{n+1}$, $0\leq t\leq1$, be a smooth family of
 strictly pseudoconvex domains such that $\Omega_0$ is the unit ball.
 Then $\Omega=\Omega_1$ satisfies
 \begin{equation}\label{chern-euler}
  \mathcal C(\Omega)=\chi(\Omega),
 \end{equation}
 and its boundary $M$ satisfies
 \begin{equation}\label{takeuchi-mu}
  \mu(M)=-\sum_{j=0}^{n}\int_M Q'_{\widehat c_j}.
 \end{equation}
\end{cor}

This proves Takeuchi's conjecture for deformations of the ball.
Let us compare \eqref{takeuchi-mu} with known results.
In dimension 3, $\mu(M)$ was introduced in \cite{BE1} and agrees
with the total $Q$-prime curvature up to normalization \cite{H2}.
In dimension 5, Marugame \cite[\S5.6 and Thm.~6.6]{M21} showed that
the integral $\calI_{\tau_2}$ is the total $\calI'$-curvature of Case
and Gover \cite{CGY}.  Then \eqref{takeuchi-mu} is their formula
relating $\mu(M)$ to the total $Q$-prime curvature and the total
$\calI'$-curvature \cite[(1.11)]{HMM}.  For Sasakian $\eta$-Einstein
manifolds, \eqref{takeuchi-mu} follows from Takeuchi's formulas
\cite{Take24}.

We also give an ambient formula for the generalized $Q$-prime curvature.
For $0\leq k\leq n$ and an ambient function $v$ with
$dd^cv$ of weight zero, define
\[
 \widet P_F v=-\frac{1}{2(k+1)(n!)^2}
 \widet\Delta^{n-k}\widet\Lambda^{k+1}
 \bigl(F(\widet R)\wedge dd^cv\bigr)\Big|_{\calN}.
\]
Set $\eta=\log(\bfr/r)$.  We show in Theorem~\ref{thm-ambient-Bj} that
\begin{equation}\label{introduction-ambient-Q-prime}
 Q'_F=\widet P_F(\eta^2).
\end{equation}
In Section~\ref{subsec-Q-prime-transformation}, we use this formula
to recover Takeuchi's transformation law \cite[Prop.~6.4]{Take23}.

We next consider characteristic numbers of degree $n+1$ other than
$\calI_{c_{n+1}}(\Omega)$.  For each Chern monomial
$F=c_{q_1}\cdots c_{q_m}$ with
$\sum q_j=n+1$, S.~Matsumoto \cite[Thm.~3.3 and \S4.8]{SM26}
constructed an intrinsic CR invariant $\mu_F(M)$ using Cheeger--Simons
differential characters and proved that
\[
 \mu_F(M)=\calI_F(\Omega)+\bZ\quad\text{in }\bR/\bZ.
\]
For $F=c_{n+1}$ the canonical real-valued lift of $\mu_F(M)$ is
$\mu(M)$, and the integer correction is $\chi(\Omega)$.  More generally,
Matsumoto expressed the correction for a lift defined by a partial
frame in terms of residues of Chern classes.  Any smooth real-valued
lift has the same first variation as $\calI_F(\Omega)$.

In dimension 5, the only $\tau_1$-free monomial of top degree is
$\tau_3$.  Its variation density is determined by the two lower-degree
densities, since \eqref{top-chern-density-relation} takes the form
\[
 \calV_{\tau_3}=3\calV_1-\frac32\calV_{\tau_2}
\]
in the trace variables.  Thus
$\calI_{\tau_3}-3\calI_1+\tfrac32\calI_{\tau_2}$ is constant along
each family in Theorem~\ref{thm-introduction-generalized-variation}.

Among Chern monomials $c_{q_1}\cdots c_{q_m}$ of degree $n+1$ with
$m\geq2$ and all $q_j\geq2$, the first example is
$c_2^2$ in dimension 7.  Matsumoto \cite[Ex.~5.6]{SM26} showed that the
real-valued lift for $c_2^2$ varies along a family of boundaries of
Reinhardt domains in $\bC^4$.  Is its first variation a universal
linear combination of those of the generalized total $Q$-prime curvatures?

Modulo terms divisible by $\tau_1$, $c_2^2$ is a nonzero multiple of
$\tau_2^2$.  In dimension 7 the two $\tau_1$-free monomials of top
degree are $\tau_4$ and $\tau_2^2$.  Relation
\eqref{top-chern-density-relation} expresses
$\calV_{\tau_2^2}-2\calV_{\tau_4}$ in terms of the three lower-degree
densities $\calV_1$, $\calV_{\tau_2}$ and $\calV_{\tau_3}$
(see \eqref{eq:quartic-elementary}).  We show that $\calV_{\tau_2^2}$
is independent of these three densities.

\begin{theorem}\label{thm:quartic-square}
 In dimension 7 the local CR invariants
 $\calV_1,\calV_{\tau_2},\calV_{\tau_3},\calV_{\tau_2^2}$
 are linearly independent over $\bC$.
\end{theorem}

The proof in Section~\ref{subsec-quartic-square} shows that
\eqref{eq:quartic-elementary} is the only linear relation up to a
constant multiple among the five densities even on boundaries of domains in $\bC^4$.
By \eqref{introduction-generalized-variation},
any deformation-invariant linear combination of the five integrals
has coefficients proportional to those of this relation, since the
normal velocity is arbitrary.  In particular, $\calI_{\tau_2^2}$ is
not a linear combination of generalized total $Q$-prime curvatures,
even up to a constant.  It is a problem yet to be studied for which
$F$ other than $c_{n+1}$ a real-valued lift of $\mu_F(M)$ admits an
integral formula in terms of local pseudohermitian invariants.

For the domains $\Omega\subset\bC^4$ in
Corollary~\ref{cor:takeuchi-ball},
\eqref{chern-euler} and Proposition~\ref{prop:tau-one-vanishing} give
\[
 8\calI_1-4\calI_{\tau_2}-\tfrac83\calI_{\tau_3}
 -2\calI_{\tau_4}+\calI_{\tau_2^2}=8(2\pi)^4.
\]
This is the only linear relation up to a constant multiple among the
five integrals and the constant $1$.  Since its constant term is nonzero,
the five integrals themselves are linearly independent.  Thus all linear relations among the
integrals of degree at most four on these domains follow from the
vanishing of $\calI_F$ for $F$ divisible by $\tau_1$.

Let us outline the proofs.
To prove Theorem~\ref{thm-introduction-generalized-variation}, we
express the first variation as a logarithmic coefficient and evaluate
it by integration by parts.  Put
$p=n+1-k$ and $\varphi=\omega^p\wedge F(W)$.  For $p>0$ we vary
the cutoff domain before taking the finite part.  For $p=0$ we
differentiate $\int_{\Omega_t}F(W_t)$ directly.  In both cases
the moving boundary contributes $-\lint_\Omega(\dot r/r)\varphi$
(see \eqref{unified-moving-boundary-residue}).  At $p=0$ the
factor $\dot r/r$ supplies the simple pole.

Taking the extensions to be fixed off a collar of $M$, we have
$\dot\varphi=dd^c\psi$ for an $(n,n)$-form $\psi$ and use
\[
 \fp\int_\Omega dd^c\psi=-\lint_\Omega\omega\wedge\psi
\]
for the interior variation.  Differentiating $\omega^p$ contributes
$-p\lint_\Omega\dot G\,\varphi$, where $\dot G=\dot r/r$.  Together
with the boundary term, this gives the factor $p+1$ in
\eqref{unified-variation-residue}.
The remaining term comes from the variation of $F(W)$, and the same
integration by parts gives \eqref{introduction-generalized-density}
also at $p=0$.

To prove Theorem~\ref{thm-takeuchi-domain},
we apply \eqref{introduction-generalized-density} to the $\tau_1$-free
parts of $\widehat c_j$.  The Bianchi identity leads to cancellation
between consecutive degrees.  The first term cancels the variation
of the volume term, and the last vanishes since $c_{n+1}(W)=O(r)$
implies $\widet\Lambda^{n+1}c_{n+1}(\widet R)=O(\bfr^2)$.

To prove Theorem~\ref{thm:quartic-square}, we realize the ball as
$2\Re w>|z|^2$, deform it by real harmonic polynomials in $z$, and
compute the leading terms of the densities at the origin.

This paper is organized as follows.  In Section~\ref{Preliminary}, we
recall the ambient metric and fix the conventions on finite parts and
logarithmic coefficients.
Section~\ref{sec-generalized-Q-prime-ambient} gives the ambient
construction of generalized $Q$-prime curvatures.
Section~\ref{sec-moving-domains} is devoted to variation formulas for
integrals over moving domains and for the curvature.
We prove Theorems~\ref{thm-introduction-generalized-variation}
and~\ref{thm-takeuchi-domain} in
Sections~\ref{sec-variation-generalized-Q-prime} and~\ref{sec-variation-examples},
respectively.
In Section~\ref{sec-ambient-contractions}, we express $\calV_{\tau_j}$
in every dimension in terms of contractions of powers of the ambient
curvature $\widet R$, and compute $\calV_{\tau_2}$ and $\calV_{\tau_3}$
in terms of $\calO$, $\|\widet R\|^2$ and $\widet\Lambda^3\tau_3(\widet R)$.
We then prove Theorem~\ref{thm:quartic-square}.

\medskip
\noindent
{\em Notations.}
We use Einstein's summation convention and assume that
\begin{itemize}
  \item
    uppercase Latin indices $A,B,C,\dots$ run from 0 to $n+1$;
  \item
    lowercase Latin indices
    $a,b,c,\dots$
    run from 1 to $n+1$;
  \item
    lowercase Greek indices $\alpha,\beta,\gamma,\dots$ run from 1 to $n$.

  \item
    We also denote the index $n+1$ by $\infty$. Thus $A$ runs through $\{0,\dots,n,\infty\}$,
    while $a$ runs through $\{1,\dots,n,\infty\}$.
    For an $(n+2)$-dimensional one-form, we may write
    \[f_{A}=(f_{0},f_{a})=(f_{0},f_{\alpha}, f_{\infty}).
    \]
\end{itemize}

\section{Preliminaries}\label{Preliminary}
\subsection{CR geometry}
Let $\Omega$ be a relatively compact strictly pseudoconvex domain with smooth boundary
$M=\pa\Omega$ in a complex manifold $X$ of dimension $n+1\ge2$.  The induced CR structure is
$T^{1,0}=\bC TM\cap T^{1,0}X$ and we set $T^{0,1}=\conj{T^{1,0}}$.
For a defining function $\rho>0$ in $\Omega$, we use the contact form
\[
  \theta=d^c\rho|_{TM},\quad\text{where } d^c=\frac{i}{2}(\pa-\conj\pa).
\]
A function on $M$ is \emph{CR pluriharmonic} if it is locally the real
part of a function annihilated by $T^{0,1}$.

Near $M$, the transverse vector field $\xi\in T^{1,0}X$ and transverse
curvature $\kappa$ are determined by
\[
  \xi\rho=1,\qquad \xi\CR dd^c\rho=i\kappa\bar\pa\rho.
\]
Complete a local frame $Z_\alpha$ of $\ker\pa\rho$ by $Z_\infty=\xi$.
In the dual coframe $(\theta^\alpha,\theta^\infty=\pa\rho)$ we have
\[
  dd^c\rho=i\,\ell_{\alpha\bar\beta}\theta^\alpha\wedge\theta^{\bar\beta}
           +i\kappa\pa\rho\wedge\bar\pa\rho.
\]
We use the Levi form $\ell_{\alpha\bar\beta}$ to raise and lower Greek
indices, so $f^\alpha=\ell^{\alpha\bar\beta}Z_{\bar\beta}f$.

\subsection{The ambient space and metric}\label{sec-ambient-metric}

We follow \cite{GG,HMM,M21,Take23}.  Let
$\pi\colon\widet X=K_X\setminus\{0\}\to X$ be the bundle projection
and set $\calN=\pi^{-1}(M)$.  For $k\in\bZ$, we identify sections of the
density bundle $\wE(k)$ with smooth complex-valued functions on $\widet X$
satisfying
\[
  \delta_\lambda^*f=|\lambda|^{2k}f,\qquad
  \delta_\lambda(\zeta)=\lambda^{n+2}\zeta,\quad \lambda\in\bC^*.
\]
Their restrictions to $\calN$ represent sections of $\calE(k)$ on $M$.

A contact form $\theta$ on $M$ is pseudo-Einstein precisely when it is
locally volume-normalized with respect to a closed nonvanishing section
of the CR canonical bundle $K_M$.  For $n\geq2$ this is equivalent to
the Webster Ricci tensor being a multiple of the Levi form \cite{Lee}.
In all dimensions, the equivalent condition we use is that the Hermitian
metric on $K_M=K_X|_M$ induced by $\theta$ extends to a flat Hermitian
metric $\widet h$ on $K_X$ in an inner collar of $M$
\cite[Prop.~2.6]{HMM}.

Fix a pseudo-Einstein contact form $\theta$ and the corresponding $\widet h$.
Since $\widet h$ is flat, each point of the collar has a neighborhood with
a holomorphic section $\zeta$ of $K_X$ satisfying $|\zeta|_{\widet h}=1$.
We call $\zeta$ a \emph{unit holomorphic frame}; it is unique up to a
constant factor of modulus one.
In a local unit holomorphic frame $\zeta$, write $w$ for the fiber
coordinate and set $z^0=w^{1/(n+2)}$.  Then
$\widet h(w\zeta)=|z^0|^{2(n+2)}$ and $\bfrho=|z^0|^2\rho$ has weight $1$.
We normalize $\bfrho$ by imposing a complex Monge--Amp\`ere equation.
On the canonical bundle $K_X$, there is a tautological $(n+1,0)$-form $\widet\zeta$
and hence $d\widet\zeta$ gives a canonical $(n+2,0)$-form on $\widet X$.
It gives a volume form on $\widet X$:
\[
\widet\vol=i^{(n+2)^2}d\widet\zeta\wedge \conj{d\widet\zeta}.
\]
We consider the Monge--Amp\`ere equation for $\bfrho\in\widet\calE(1)$ in a neighborhood of $\calN\subset\widet X$:
\[
(dd^c\bfrho)^{n+2}=k_n\,\widet\vol,\qquad k_n=-\frac{(n+1)!}{n+2}.
\]
The constant $k_n$ is chosen so that $\bfrho=|z^0|^2(1-|z|^2)$ is a
solution for the unit ball in $\bC^{n+1}$ with
$\zeta=dz^{1}\wedge\cdots\wedge dz^{n+1}$.
Fefferman's theorem \cite{F1} on approximate solutions admits the
following homogeneous reformulation.

\begin{prop}[{\cite[Prop.~2.2]{HMM}}]\label{MA-prop}
  There exists a defining function $\bfr\in\widet\calE(1)$ of $\calN$ such that
  \begin{equation}\label{MA-eq}
    (dd^c\bfr)^{n+2}=k_n(1+\calO\bfr^{n+2})\widet\vol
  \end{equation}
  for a function $\calO\in\widet\calE(-n-2)$.  Moreover, such an $\bfr$ is unique modulo $O(\bfr^{n+3})$ and $\calO$ modulo $O(\bfr)$ is independent of the choice of $\bfr$.
\end{prop}

We call $\bfr$ the \emph{Fefferman defining function} and $\calO$ the
\emph{obstruction function} of Graham \cite{Gr2}.

The representative $r=\bfr\widet h^{-1/(n+2)}$ satisfies
$\theta=d^cr|_{TM}$.  In the above trivialization, $\bfr=|z^0|^2r$.
Over the inner collar $r>0$, define a local section
$\iota$ of $\pi$ by
\[
  \iota(z)=(r^{-1/2},z),\qquad \iota^*\bfr=1.
\]
For $S^1$-invariant covariant tensors, the pull-backs by $\iota$ and
$\zeta$ are independent of the choice of unit holomorphic frame.
For $u\in C^\infty(\ol\Omega)$, its homogeneous extension of weight $k$
is $\widet u=|z^0|^{2k}u$.  Thus
\begin{equation}\label{homogeneous-extension-convention}
  \zeta^*\widet u=u,\qquad \iota^*\widet u=r^{-k}u.
\end{equation}
For $v\in\calE(-n-1)$, we write
$\int_M v=\int_M\zeta^*v\,\theta\wedge(d\theta)^n$.
We write $O(\bfr^m)$ and $O(r^m)$ for smooth multiples of $\bfr^m$
and $r^m$, respectively.

We next introduce the two metrics used below.
Set $G=\log r$ in a collar of $M$.  There it defines a K\"ahler metric $g$
with K\"ahler form $\omega=dd^{c}G$ and volume form
$dv=\omega^{n+1}/(n+1)!$.  In components, we have
\[
  g_{a\ol b}=-\pa_{a\ol b}G.
\]
We use this \emph{approximate Cheng--Yau metric} and its curvature
only in a collar of $M$.
Taking $\rho=r$ in the construction above, we use the coframe
$\theta^{\alpha},\theta^{\infty}=\pa r$.  In this coframe,
\begin{equation}\label{g-boundary-frame}
  (g_{a\ol b})=
  \begin{pmatrix}
    r^{-1}\ell_{\alpha\ol\beta} & 0\\
    0 & r^{-2}(1+\kappa r)
  \end{pmatrix},
  \qquad
  (g^{a\ol b})=
  \begin{pmatrix}
    r\,\ell^{\alpha\ol\beta} & 0\\
    0 & r^{2}/(1+\kappa r)
  \end{pmatrix}.
\end{equation}
Since $\bfr=|z^0|^2r$ and $\log|z^0|^2$ is pluriharmonic, we have
$\pi^*\omega=dd^c\log\bfr$ near $\calN$.  Thus $dd^c\log\bfr$ vanishes
on the fiber direction $Z_0=z^0\pa_{z^0}$ and is the pull-back of the
K\"ahler form of $g$.

The \emph{ambient metric} is the Lorentz--K\"ahler metric
$\widet g=\widet g[\bfr]$ with K\"ahler form $\widet\omega=dd^{c}\bfr$.
In components,
\[
  \widet g_{A\conj B}=-\pa_{A\ol B}\bfr,
\]
which has signature $(n+1,1)$.  We use $\widet g$ and its inverse to lower and raise
upper case indices.  In the frame $Z_0=z^0\pa_{z^0}$, $Z_a=\pa_a$
and its dual coframe $dz^0/z^0,dz^a$, one has \cite[(5.9)]{GG}
\begin{equation}\label{wtGformula}
  \begin{aligned}
    \widet g_{A\conj B}&=
    \bfr
    \begin{pmatrix}
      -1 &-G_{\ol b} \\
      -G_{a} &   g_{a\ol b}-G_{a}G_{\ol b}
    \end{pmatrix},
    \\
    \,\widet g^{A\conj B}&=\bfr^{-1}
    \begin{pmatrix}
      -1+G^{c}G_{c} & -G^{\ol b}\\
      -G^{a} & g^{a\ol b}
    \end{pmatrix}.
  \end{aligned}
\end{equation}

By \eqref{wtGformula}, $\det(\widet g_{A\ol B})=-\bfr^{n+2}\det(g_{a\ol b})$
in this frame.  Thus $\Ric(\widet g)=\pi^*(\Ric(g)+(n+2)g)$.
Since $d\widet\zeta$ is a holomorphic $(n+2,0)$-form, \eqref{MA-eq} gives
\[
 \Ric(\widet g)_{A\ol B}
 =-\pa_{A\ol B}\log(1+\calO\bfr^{n+2}).
\]
In particular, $\Ric(\widet g)=O(\bfr^n)$.

Conversely, for a defining function $\bfrho$ of weight $1$ write
$(dd^c\bfrho)^{n+2}=k_n H\,\widet\vol$.  The boundary normalization
in the Introduction is $H|_{\calN}=1$.  The Ricci condition gives
$\pa\bar\pa\log H=O(\bfrho^n)$.  Write $\log H=\bfrho^m b$ with
$m\geq1$ and $b$ smooth.  For $m=1$, restriction to complex tangent
vectors gives $b|_{\calN}=0$ since the Levi form is nonzero.
For $2\leq m\leq n+1$, the coefficient of $\bfrho^{m-2}$ in the
complex Hessian is $m(m-1)b\,\pa\bfrho\otimes\bar\pa\bfrho$ along
$\calN$, so again $b|_{\calN}=0$.  Induction gives
$H=1+O(\bfrho^{n+2})$, as in \eqref{MA-eq}.

Let $L=\omega\wedge$ and $\widet L=\widet\omega\wedge$, and denote their
adjoints with respect to $g$ and $\widet g$ by $\Lambda$ and
$\widet\Lambda$, respectively.  For a differential form $\varphi$ on
$\Omega$ pulled back to $\widet X$, the lower-right block of
\eqref{wtGformula} gives
\begin{equation}\label{Lambda-comparison}
  \widet\Lambda^{j}\varphi=\bfr^{-j}\Lambda^{j}\varphi,
  \qquad j\geq1.
\end{equation}
Here and below we omit the pull-back symbol $\pi^{*}$.

Let $\nabla$ and $\widet\nabla$ be the Levi--Civita connections of $g$
and $\widet g$, respectively.  With $\Delta=\nabla^a\nabla_a$ and
$\widet\Delta=\widet\nabla^A\widet\nabla_A$, \eqref{wtGformula} gives
\begin{equation}\label{wtDelta-Delta}
  \widet\Delta(\bfr^{k} u)=\bfr^{k-1}\big(\Delta-k(n+1+k)\big)u, \quad u\in\wE(0).
\end{equation}

Let $R_{a}{}^{b}$ and $\widet R_{A}{}^{B}$ be the curvatures of
$\nabla$ and $\widet\nabla$, respectively.  Since $g$ is
singular at the boundary, so is $R_{a}{}^{b}$.
Let
\[
  K_{a}{}^{b}
  =\big(\delta_a{}^bG_{c\ol d}+\delta_c{}^bG_{a\ol d}\big)
  dz^{c}\wedge dz^{\ol d}
  =
  \delta_{a}{}^{b}\pa\ol\pa G
  +\nabla_{\ol d}G_{a}\,dz^{b}\wedge dz^{\ol d}.
\]
This form is independent of the choice of coordinates $z^a$.
Then
\begin{equation}\label{WRK}
  W_{a}{}^{b}=R_{a}{}^{b}-K_{a}{}^{b}
\end{equation}
is smooth up to the boundary.  Moreover,
\[
  W_{a}{}^{b}\wedge dz^{a}=R_{a}{}^{b}\wedge dz^{a}=0.
\]

We call $W_a{}^b$ the \emph{renormalized curvature}.  In general,
$W_a{}^b$ is not the trace-free part of $R_a{}^b$.  It is obtained by
subtracting from $R_a{}^b$ the form $K_a{}^b$, which is determined by
the K\"ahler form.  When $g$ is K\"ahler--Einstein, the renormalized
curvature agrees with the Bochner tensor.

Near the boundary, we have $g_{a\ol b}=-\pa_{a\ol b}G$ and so $\nabla K_{a}{}^{b}=0$.
Hence $W_{a}{}^{b}{}_{c\ol d}$ also satisfies the Bianchi identity.
In terms of the exterior covariant derivative $d^{\nabla}$ for
$\operatorname{End}(TX)$-valued $(p,q)$-form, it is given as
\[
  d^{\nabla}W_{a}{}^{b}=d^{\nabla}R_{a}{}^{b}=0.
\]
In components, the $(2,1)$ and $(1,2)$ parts give
\[
  \nabla_{[e\vphantom{\ol d}}W_{|a|\vphantom{\ol d}}{}^b{}_{c]\ol d}=0,\qquad
  \nabla_{[\ol e\vphantom{\ol d}}W_{|a\vphantom{\ol d}}{}^b{}_{c|\ol d]}=0.
\]
Brackets denote normalized skew-symmetrization, separately for lower
and upper indices.  Vertical bars enclose the excluded indices.

The curvature $W$ is also obtained from the renormalized connection
$\overline\nabla$.  Recall from \cite[(4.1)]{M21} that its connection
form $\overline{\psi}_{a}{}^{b}=\overline{\Gamma}_{ac}{}^{b}dz^{c}$ is
given by
\begin{equation}\label{olGamma}
  \overline{\Gamma}_{ac}{}^{b}
  :=\Gamma_{ac}{}^{b}+\delta_a{}^bG_c+\delta_c{}^bG_a.
\end{equation}
The upper matrix index is the output index.  Thus the curvature of
$\overline\nabla$ is
\[
 \overline\Psi_a{}^b=d\overline\psi_a{}^b
                 +\overline\psi_c{}^b\wedge\overline\psi_a{}^c.
\]
Equivalently, the quadratic term is
$-\overline\psi_a{}^c\wedge\overline\psi_c{}^b$.
A direct computation from this formula gives
\[
  \overline{\Psi}_{a}{}^{b}=W_{a}{}^{b}+U_{a}{}^{b},
  \qquad U_{a}{}^{b}=u_{a}\wedge dz^{b},
\]
where
\[
  u_{a}=\big(G_{ak}+G_{a}G_{k}\big)dz^{k}-G_{k}\overline{\psi}_{a}{}^{k}.
\]
Thus $U_a{}^b$ has type $(2,0)$.
We extend $\overline\nabla$ to the interior by a partition of unity,
using a Chern connection there.  Thus its $(0,1)$ part is $\bar\pa$
on $\Omega$ and $\overline\Psi$ has no $(0,2)$ part.  We use
$W=\overline\Psi^{(1,1)}$ also in the interior.

The following formulas compare the renormalized and ambient connections.
\begin{prop}[{\cite[Lem.~3.2]{BE2}}]
  The Christoffel symbols $\overline{\Gamma}_{ac}{}^{b}$ and $\widet\Gamma_{AC}{}^{B}$
  of the connections $\overline{\nabla}$ and $\widet\nabla$ satisfy
  \begin{alignat}{2}
    &\widet\Gamma_{A0}{}^{B}&&=\widet\Gamma_{0A}{}^{B}=\delta_{A}{}^{B}, \notag\\
    &\widet\Gamma_{ac}{}^{0}&&=G_{ac}+G_{a}G_{c}-\overline{\Gamma}_{ac}{}^{b}G_{b},\notag\\
    &\widet\Gamma_{ac}{}^{b}&&=\overline{\Gamma}_{ac}{}^{b}.
    \label{wtGamma3}
  \end{alignat}
  The components of $\widet R_{A}{}^{B}$ and  $\widet R_{A\ol B}:=\widet R_{A}{}^{C}\widet g_{C\ol B}$ are given by
  \begin{alignat}{2}\label{wtRABup}
    \widet R_{a}{}^{b}&=&&W_{a}{}^{b},
    \quad\widet R_{0}{}^{B}=0,\quad \widet R_{a}{}^{0}=-G_{c}W_{a}{}^{c},
    \\
    \label{wtRAB}
    \widet R_{a\ol b}&=\bfr&&W_{a\ol b}, \quad
    \widet R_{0\ol B}=\widet R_{A\ol 0}=0,
  \end{alignat}
  where
  $W_{a\ol b}=W_{a}{}^{c}g_{c\ol b}$.
  In these formulas the pull-back by $\pi$ is omitted on the right-hand sides.
\end{prop}
The connection formulas and \eqref{wtRABup} follow from
\cite[(4.3) and (4.4)]{M21}.  Lowering the upper index in
\eqref{wtRABup} using \eqref{wtGformula} gives \eqref{wtRAB}.

For the unit ball with $r=1-|z|^2$, the ambient potential
$\bfr=|z^0|^2-|z^0z|^2$ is quadratic in the coordinates $(z^0,z^0z)$,
so $\widet g$ is flat and $W=0$ by \eqref{wtRABup}.

\subsection{Characteristic forms on the ambient space}
Let $F\in\bC[\tau_1,\tau_2,\ldots]$ be homogeneous of degree $k$.
Then $F(W)$ is a smooth $(k,k)$-form on $\Omega$, while
$F(\widet R)$ is defined near $\calN$.  By \eqref{wtRABup},
$\widet R_0{}^B=0$, so every term in $\tr((i\widet R)^j)$ with
a summation index equal to $0$ vanishes.  The remaining terms give
$\tau_j(\widet R)=\pi^*\tau_j(W)$ since $\widet R_a{}^b=\pi^*W_a{}^b$.
Thus
\[
  F(\widet R)=\pi^*F(W) \quad \text{near }\calN.
\]

\begin{rem}[Boundary behavior of the renormalized curvature]\label{rem:boundary-W}
Since $rG_c=r_c$, pulling back \eqref{wtRABup} by $\zeta$ gives
\[
  r_c W_a{}^c=-r\,\zeta^*\widet R_a{}^0=O(r).
\]
This holds as an identity of two-forms for every $a$.  Thus at $p\in M$,
$W_p(U,\bar V)$ has image in $T_p^{1,0}M$ for all $U,V\in T_p^{1,0}X$.
In the frame of \eqref{g-boundary-frame}, each term of $\det(-iW)$
contains one factor $W_a{}^\infty=O(r)$.  Since
$\det(g^{a\bar b})=O(r^{n+2})$, we obtain
\[
  c_{n+1}(W)=O(r),\qquad \Lambda^{n+1}c_{n+1}(W)=O(r^{n+3}).
\]
\end{rem}

By the Bianchi identity, $F(\overline\Psi)$ is closed.  Since
$\overline\Psi$ has no $(0,2)$ part, $F(W)=F(\overline\Psi)^{(k,k)}$
on $\Omega$ and hence
\[
  \omega^{n+1-k}\wedge F(W)=\omega^{n+1-k}\wedge F(\overline\Psi).
\]
Near $M$ we have $F(W)=F(\overline\Psi)$ by \cite[Prop.~4.5]{M21}.

For a covariant $(1,1)$-tensor $f$ on the inner collar $r>0$, we use
the lift $\widet f=\bfr^{-k}\pi^*f$.  Its pull-backs and those in
\eqref{homogeneous-extension-convention} are given by
\[
  \renewcommand{\arraystretch}{1.3}
  \begin{array}{l|c|c}
    & \zeta^* & \iota^* \\ \hline
    \widet u=|z^0|^{2k}u & u & r^{-k}u \\
    \widet f=\bfr^{-k}\pi^*f & r^{-k}f & f
  \end{array}
\]
In the frame of \eqref{wtGformula},
\[
  \widet f_{a\ol b}=\bfr^{-k}f_{a\ol b},\qquad
  \widet f_{0\ol B}=\widet f_{A\ol 0}=0.
\]
Thus $Z_0\widet f_{A\ol B}=-k\widet f_{A\ol B}$, and raising an index
lowers the weight by one.  In formulas with a free index $A$, terms
with the corresponding index $a$ are understood to vanish for $A=0$.

\begin{prop}\label{lifting-prop}
  For the lift $\widet f=\bfr^{-k}\pi^*f$ we have
  \begin{align*}
    \bfr^{k+1}\widet\nabla_{B}\wf_{A}{}^{B}
    &=\overline{\nabla}^{\ol b}f_{a\ol b}+G^{\ol b}f_{a\ol b}
    -\delta_{A}{}^{0}f_{b}{}^{b} \\
    &=\nabla_{b}f_{a}{}^{b}-G_{a}f_{b}{}^{b}
    -\delta_{A}{}^{0}f_{b}{}^{b},
  \end{align*}
  where $\overline{\nabla}^{\ol b}f_{a\ol b}:=g^{c\ol b}\overline{\nabla}_{c}f_{a\ol b}$.
  Consequently,
  \[
    \bfr^{k+2}\,\widet\nabla^{B}{}_{A}\wf_{B}{}^{A}=\nabla^{b}{}_{a}f_{b}{}^{a}+(n-k)f_{b}{}^{b}.
  \]
\end{prop}
\begin{proof}
  Since $\wf_{0\ol B}=\wf_{A\ol 0}=0$, the only connection term that contributes is
  \[
    \widet\nabla_{C}\widet f_{A\ol B}
    =Z_{C}\widet f_{A\ol B}-\widet\Gamma_{CA}{}^{d}\widet f_{d\ol B}.
  \]
  When $C=0$, we have
  \[
    \widet\nabla_{0}\widet f_{A\ol B}=Z_{0}\widet f_{A\ol B}-\delta_{A}{}^{d}\widet f_{d\ol B}=-(k+1)\widet f_{A\ol B}.
  \]
  When $C=c$, using $\widet\Gamma_{ca}{}^{b}=\overline{\Gamma}_{ca}{}^{b}$ and
  $\widet\Gamma_{c0}{}^{b}=\delta_{c}{}^{b}$, we have
  \begin{align*}
    \widet\nabla_{c}\widet f_{A\ol B}&=Z_{c}\widet f_{a\ol b}-\widet\Gamma_{cA}{}^{d}\widet f_{d\ol b}
    \\
    &=\bfr^{-k}\bigl(\overline{\nabla}_{c}f_{a\ol b}-kG_{c}f_{a\ol b}
    -\delta_{A}{}^{0}f_{c\ol b}\bigr).
  \end{align*}
  Hence
  \begin{align*}
    g^{c\ol b}\widet\nabla_{c}\widet f_{A\ol b}
    &=\bfr^{-k}\bigl(\overline{\nabla}^{\ol b}f_{a\ol b}
    -kG^{\ol b}f_{a\ol b}-\delta_{A}{}^{0}f_{b}{}^{b}\bigr).
  \end{align*}
  Thus we get
  \begin{align*}
    \widet\nabla_{B}\widet f_{A}{}^{B}
    &=\widet g^{0\ol b}\widet\nabla_{0}\widet f_{A\ol b}+\widet g^{c\ol b}\widet\nabla_{c}\widet f_{A\ol b}\\
    &=\bfr^{-1}\big((k+1)G^{\ol b} \widet f_{a\ol b}+g^{c\ol b}\widet\nabla_{c}\widet f_{A\ol b}\big)\\
    &=\bfr^{-k-1}\bigl(\overline{\nabla}^{\ol b}f_{a\ol b}
    +G^{\ol b}f_{a\ol b}-\delta_{A}{}^{0}f_{b}{}^{b}\bigr).
  \end{align*}
  Let us set $\widet f_{A}=\widet\nabla_{B}\widet f_{A}{}^{B}$ and
  $f_{a}=\overline{\nabla}^{\ol b}f_{a\ol b}+G^{\ol b}f_{a\ol b}$; equivalently,
  $f_{a}=\nabla_{b}f_{a}{}^{b}-G_{a}f_{b}{}^{b}$. Then we have
  \[
    \wf_{A}=\bfr^{-k-1}(f_{a}-\delta_{A}{}^{0}f_{b}{}^{b}).
  \]
  Using  $\widet g^{A\ol 0}+\widet g^{A\ol c}G_{\ol c}=-\bfr^{-1}\delta_{0}{}^{A}$, we compute
  \begin{align*}
    \widet\nabla^{A}\widet f_{A}&
    =\widet g^{A\ol 0}\ol Z_{0}\widet f_{A}+\widet g^{A\ol c}
    Z_{\ol c}\widet f_{A}
    \\
    &=-(k+1)(\widet g^{A\ol 0}+\widet g^{A\ol c}G_{\ol c})\widet f_{A}
    +\widet g^{A\ol c}\bfr^{-k-1}Z_{\ol c} (f_{a}-\delta_{A}{}^{0} f_{b}{}^{b})
    \\
    &= \bfr^{-k-2}\big(-(k+1)f_{b}{}^{b}+\nabla^{a}f_{a}+G^{\ol c}\nabla_{\ol c} f_{b}{}^{b}\big).
  \end{align*}
  Since
  \begin{align*}
    \nabla^{a}f_{a}&=\nabla^{a}{}_{b}f_{a}{}^{b}-(\nabla^{a}G_{a})f_{b}{}^{b}-G_{a}\nabla^{a}f_{b}{}^{b}\\
    &=\nabla^{a}{}_{b}f_{a}{}^{b}+(n+1)f_{b}{}^{b}-G_{a}\nabla^{a}f_{b}{}^{b},
  \end{align*}
  we get
  \[
    \widet\nabla^{A}\widet f_{A}=\bfr^{-k-2}\big(\nabla^{a}{}_{b}f_{a}{}^{b}+(n-k)f_{b}{}^{b}\big).
    \qedhere
  \]
\end{proof}

\subsection{Finite parts and logarithmic coefficients}\label{subsec-fp-lp}

For the approximate metric, $\omega$ and the Chern forms $F(R)$
have at most pole-type singularities along $M$.
For $p=n+1-k>0$,
the closedness of $F(\overline\Psi)$ and Stokes' theorem give
\[
 \int_{\Omega^\epsilon}\omega^p\wedge F(W)
 =\epsilon^{-p}\int_{\pa\Omega^\epsilon}
   d^cr\wedge(dd^cr)^{p-1}\wedge F(W).
\]
The boundary integral is smooth in $\epsilon$ down to $\epsilon=0$.
For $p=0$ the integral on the left converges.

The integral \eqref{definition-renormalized-integral-IF} is independent
of the interior extensions of $r$ and the connection.  For $p>0$ this
follows from the boundary integral above and for $p=0$ from Chern--Weil
transgression, since $F(W)=F(\overline\Psi)$ in top degree.

First fix $\theta$ and change $\bfr$.  By Proposition~\ref{MA-prop},
$\hat r=r+O(r^{n+3})$.  Changing only the cutoff changes the integral
by $O(\epsilon^{k+1})$, since $\omega^p\wedge F(W)$ has a pole of order
at most $p+1$.  To compare the integrands, note that
\[
 d^c\log(\hat r/r)=O(r^{n+1}),\qquad
 \widehat{\overline\nabla}-\overline\nabla=O(r^{n+1}).
\]
Indeed, in \eqref{wtGamma3} the only term of order $\bfr^n$ from
three derivatives of $\hat\bfr-\bfr$ vanishes on contraction with
$\widet g^{b\ol C}$, since $\widet g^{b\ol C}\bfr_{\ol C}=0$.
Interpolate linearly between the two potentials and between the two
renormalized connections.  Each term in the transgression of
$\omega^p\wedge F(\overline\Psi)$ contains one of the two differences
above and $n$ curvature factors.  On $\pa\Omega^\epsilon$ the pullbacks
of the K\"ahler forms are $O(\epsilon^{-1})$ and those of the
renormalized curvatures are bounded.  Thus the boundary integral
is $O(\epsilon)$.

Next fix $\bfr$ and change $\theta$ to $e^\Upsilon\theta$, where
$\Upsilon$ is pluriharmonic near $M$.  Then $\hat G=G+\Upsilon$,
so $\omega$ and $W$ are unchanged near $M$.  For $p>0$, Stokes'
theorem and \eqref{finite-part-boundary-residue} below give
\[
 \calI_F(\Omega)=\lint_\Omega dG\wedge d^cG\wedge B,\qquad
 B=\omega^{p-1}\wedge F(W).
\]
The logarithmic coefficient of a fixed form with at most pole-type
singularities is independent of the cutoff \cite[Lem.~4.10]{M21}.
Indeed, integrating a Laurent expansion between
$r=\epsilon$ and $r=\epsilon f(x,\epsilon)$ with $f$ smooth and positive
gives no $\log\epsilon$ term.

Following Marugame \cite[Thm.~1.1 and Prop.~4.11]{M21}, write $B=d\gamma$ on the
collar with $\gamma$ having at most
pole-type singularities.  For $p>1$ this follows from $\omega=dd^cG$
and the closedness of $F(W)$.  For $p=1$ it follows from
\cite[Cor.~4.7]{M21} if $n\geq2$.  If $p=n=1$, $F(W)$ represents a
multiple of $c_1(K_X)$, which vanishes on the collar by flatness.
Since $B$ has type $(n,n)$ and $dd^c\Upsilon=0$,
\[
 (d\hat G\wedge d^c\hat G-dG\wedge d^cG)\wedge B
 =d\bigl((d\hat G+dG)\wedge d^c\Upsilon\wedge\gamma\bigr).
\]
The integral of the right-hand side has no logarithmic term by Stokes'
theorem.  This proves independence of $\theta$ for $p>0$.

In top degree,
S.~Matsumoto \cite[Thm.~3.3 and \S4.8]{SM26} identifies the Chern
monomial integrals modulo $\bZ$ with intrinsic CR invariants using
Cheeger--Simons differential characters.  The real-valued integrals
are therefore constant along the path $e^{t\Upsilon}\theta$,
$0\leq t\leq1$.

To evaluate \eqref{definition-renormalized-integral-IF} using the
Cheng--Yau metric, suppose $\Omega$ is Stein.
Let $\omega_u$ and $R$ be the K\"ahler form and
curvature of its complete Cheng--Yau metric~\cite{ChengYau} with
Einstein constant $-(n+2)$.  By the argument in
Section~\ref{sec-variation-T1}, $\widet h$ extends as a flat metric over
$\Omega$.  Write $u^{n+2}\widet h$ for the metric on $K_X$ induced
by the Cheng--Yau metric.  Then $\omega_u=dd^c\log u$.
In general, $u$ is not smooth up to the boundary $M$.  Its
Lee--Melrose expansion~\cite{LM} has the form
\[
 u=r+b\,r^{n+3}\log r+a\,r^{n+3}+o(r^{n+3}),
\]
where $a$ and $b$ are smooth up to $M$.
In particular, $d^cu|_{TM}=d^cr|_{TM}=\theta$.

With $K$ defined as in Section~\ref{sec-ambient-metric} using $G=\log u$,
the Bochner tensor is $W_u=R-K$.  In particular, $W_u=0$ for the complex
hyperbolic metric.  Regard $W_u$ and $K$ as $\End(T^{1,0}X)$-valued
$(1,1)$-forms.
In holomorphic coordinates the components $(W_u)_a{}^b{}_{c\ol d}$ are
continuous up to $M$ \cite[\S2]{BE2}, while those of $K$ have a pole
of order two.  This boundary behavior depends on the position of the indices.

Here $\tau_1(W_u)=0$, and for $j\geq1$ we have
\[
 \tau_j(R)=(n+2)(-\omega_u)^j+
 \sum_{\ell=2}^j\binom{j}{\ell}(-\omega_u)^{j-\ell}\wedge\tau_\ell(W_u).
\]
The renormalized connection $\overline\nabla_u$ obtained from $u$ has
$W_u$ as the $(1,1)$ part of its curvature.  The Lee--Melrose expansion
and the local calculation in \cite[\S4.4]{M21} give
\[
 d^c\log(u/r)=O(r^{n+1}\log r),\qquad
 \overline\nabla_u-\overline\nabla=O(r^{n+1}\log r).
\]
The same transgression argument as for $\hat r$ now gives a boundary
integral of order $O(\epsilon\log\epsilon)$.
Thus the two metrics give the same value in
\eqref{definition-renormalized-integral-IF}, which is independent
of $r$ by the argument above.

For $F$ homogeneous of degree $n+1$, collecting powers of $\omega_u$
in the trace identity and using \eqref{definition-renormalized-integral-IF}
now gives
\[
 \fp\int_\Omega F(R)=\calI_F(\Omega)+\sum_{k=0}^n\calI_{F_k}(\Omega).
\]
Here $F_k$ is determined by $F$ and is homogeneous of degree $k$ in
$\tau_2,\tau_3,\ldots$.  The first term is the convergent integral
of $F(W_u)$, and the $k=0$ summand is a multiple of the renormalized
volume.  The same calculation gives the cutoff expansion
\[
 \int_{\Omega^\epsilon}F(R)
 =\sum_{j=1}^{n+1}a_j\epsilon^{-j}+\fp\int_\Omega F(R)+o(1)
 \quad(\epsilon\to0).
\]

For a $(2n+1)$-form $\beta$ with at most pole-type singularities,
we likewise denote the constant term in the expansion of
$\int_{\pa\Omega^\epsilon}\beta$ by $\fp\int_{\pa\Omega^\epsilon}\beta$.

\begin{lem}\label{lem:top-flux-e4}
Let $\beta$ be a $(2n+1)$-form with at most pole-type singularities
and smooth Laurent cutoff expansions.  Then
\begin{equation}\label{finite-part-boundary-residue}
 \fp\int_{\partial\Omega^\epsilon}\beta
 =\lint_\Omega dG\wedge\beta.
\end{equation}
If $\varphi$ is a globally defined $(n,n)$-form with the same regularity, then
\begin{equation}\label{eq:top-flux-e4}
 \fp\int_\Omega dd^c\varphi=-\lint_\Omega\omega\wedge\varphi.
\end{equation}
The form $\varphi$ need not be closed.
\end{lem}
\begin{proof}
Write the tangential part of $\beta$ in a collar as
$\sum_{j=-N}^0 r^j\beta_j+O(r)$.  With the induced boundary orientation,
the constant coefficient of its boundary integral is $\int_M\beta_0$,
whereas collar integration of $dG\wedge\beta$ gives
\[
 -\int_\epsilon^{\epsilon_0}\sum_{j=-N}^0
 r^{j-1}\int_M\beta_j\,dr+O(1).
\]
Its $\log\epsilon$ coefficient is also $\int_M\beta_0$.
This proves \eqref{finite-part-boundary-residue}.
Stokes' theorem and this identity with $\beta=d^c\varphi$ give
$\fp\int_\Omega dd^c\varphi=\lint_\Omega dG\wedge d^c\varphi$.
Type and degree imply $dG\wedge d^c\varphi=d\varphi\wedge d^cG$.
Since
\[
 d(\varphi\wedge d^cG)=d\varphi\wedge d^cG+\varphi\wedge\omega
\]
has a Laurent primitive, its integral has zero logarithmic coefficient.
This proves \eqref{eq:top-flux-e4}.
\end{proof}

\section{Generalized \texorpdfstring{$Q$}{Q}-prime curvature in terms of the ambient metric}
\label{sec-generalized-Q-prime-ambient}

In this section, we give the ambient construction of generalized
$Q$-prime curvature, starting from the logarithmic coefficient formulation
of \cite{Take23}.

\subsection{Takeuchi's operator and its ambient formula}
Let $F$ be an Ad-invariant polynomial of homogeneous degree $k$, where
$0\leq k\leq n$, and set $p=n-k+1$.
For the sources $\psi_j$ below, write Takeuchi's Dirichlet problem
near $M$ using $\Box_+=-\Delta$ as
\begin{equation}\label{Delta-equation}
 -\Delta u_j=\psi_j+O(r^{n+2}\log r),\qquad
 u_j=A_j+B_jr^{n+1}\log r,\qquad A_j|_M=0.
\end{equation}
Here $A_j$ and $B_j$ are smooth up to $M$, and $\psi_j$ determines $B_j|_M$
\cite[Thm.~3.5]{Take23}.

\begin{defn}[{\cite[Def.~4.2]{Take23}}]\label{def-takeuchi-PF}
  For $f\in\calE(0)$, choose an extension $\widet f$ satisfying
  $\Delta\widet f=O(r^{n+1})$ and set
  \begin{equation}\label{ddcf-varphi}
   dd^c\widet f\wedge\omega^{p-1}\wedge F(W)=\psi_f\,\omega^{n+1}.
  \end{equation}
  In our normalization, Takeuchi's generalization $P_F$ of the critical
  CR GJMS operator is given with respect to $\theta$ by
  \[
   P_{F,\theta}f=\frac{(n+1)^2}{2}B_f|_M.
  \]
\end{defn}

\begin{defn}[{\cite[Def.~6.2]{Take23}}]\label{def-takeuchi-QF}
  Define $\psi_Q$ by
  \begin{equation}\label{ddc-log-log}
   \frac{2}{p}\left(r^{-1}dd^cr\right)^p\wedge F(W)=\psi_Q\,\omega^{n+1}.
  \end{equation}
  In our normalization, Takeuchi's generalized $Q$-prime curvature
  $Q'_F$ is given with respect to $\theta$ by
  \[
   Q'_{F,\theta}=\frac{(n+1)^2}{2}B_Q|_M.
  \]
\end{defn}

\begin{rem}[Normalization]\label{rem-Q-prime-normalization}
For $F=1$, $Q'_F$ is a constant multiple of the $Q$-prime
curvature.  We write $Q_F^{\prime,\mathrm{Tak}}$ for the generalized
$Q$-prime curvature in the normalization of
\cite{Take23}, with the same invariant polynomial $F$.
Takeuchi uses
$\rho^{n+1}\log(-\rho)$ with $\rho=-r$, so
$Q_F^{\prime,\mathrm{Tak}}=(-1)^{n+1}B_Q|_M$ for the same $\theta$.  Hence
\[
 Q'_F=(-1)^{n+1}\frac{(n+1)^2}{2}Q_F^{\prime,\mathrm{Tak}}.
\]
By this relation and $d^c_{\mathrm{Tak}}=-d^c$, Takeuchi's formula
\cite[Thm.~1.1]{Take23} becomes \eqref{total-Q-prime-finite-part}, where
$\calI_F=\lint_\Omega dG\wedge d^cG\wedge\omega^{p-1}\wedge F(W)$ by
Section~\ref{subsec-fp-lp}.
\end{rem}

We now identify the two logarithmic coefficients using the ambient metric.
\begin{theorem}\label{thm-ambient-Bj}
  Set $\widet u_f=\widet f$ and $\widet u_Q=\eta^2$, where
  $\eta=\log(\bfr/r)$,
  and define $\widet I_j\in\widet\calE(-k-1)$ by
  \[
    \widet I_j
    =\widet\Lambda^{k+1}
    \big(F(\widet R)\wedge dd^c\widet u_j\big),
    \qquad j=f,Q.
  \]
  Let $\widet B_j\in\widet\calE(-n-1)$ be the homogeneous extension of the
  coefficient $B_j$ in \eqref{Delta-equation}.  Then
  \begin{equation}\label{ambient-Bj}
    \widet B_j
    =-\frac{1}{(k+1)((n+1)!)^2}
    \widet\Delta^{n-k}\widet I_j+O(\bfr),
    \qquad j=f,Q.
  \end{equation}
  In particular, $P_{F,\theta}f=\zeta^*\widet P_F(\widet f)$ and
  $Q'_{F,\theta}=\zeta^*\widet P_F(\eta^2)$.
\end{theorem}

We prove the theorem in two steps.  First, we identify the functions $\psi_j$
with pull-backs of the ambient expressions $\widet I_j$.

\begin{prop}\label{pull-back-prop}
  The functions $\psi_j$ defined in \eqref{ddcf-varphi} and \eqref{ddc-log-log}
  satisfy
  \begin{equation}\label{pull-back-Ij}
    \psi_j=a_{n,k}\iota^{*}\widet I_j,
    \qquad j=f,Q.
  \end{equation}
  Here
  \[
    a_{n,k}:=\frac{(n-k)!}{(k+1)!(n+1)!}.
  \]
\end{prop}

To prove these formulas, we first record the basic pull-back identities for $\bfr$ and $\eta$.

\begin{lem}\label{lem-basic-pullbacks}
  For the embedding $\iota$ associated with the chosen defining function $r$, we have
  \begin{equation}\label{d-log-zz}
    \begin{aligned}
      \iota^{*}d\eta&=-dG,
      &\iota^{*}d^{c}\eta&=0.
    \end{aligned}
  \end{equation}
  \begin{equation}\label{iota-dr}
    \begin{aligned}
      \iota^{*}d\bfr&=0,
      &\iota^{*}\pa\bfr&=-\iota^{*}\overline\pa\bfr=-i\,d^{c}G.
    \end{aligned}
  \end{equation}
  \begin{align}
    \iota^{*}\widet\omega&=\omega.
    \label{iota-omega}
  \end{align}
  Let $Z=z^{0}\pa_{z^{0}}$ be the Euler vector field and let
  $\ol Z=\ol z^{0}\pa_{\ol z^{0}}$ denote its conjugate.  For contractions by these vector fields,
  \begin{align}
    Z\CR d\eta&=\ol Z\CR d\eta=1,
    &
    Z\CR d^{c}\eta&=-\ol Z\CR d^{c}\eta=\frac{i}{2},
    \label{Z-eta}
    \\
    Z\CR\widet\omega&=-i\,\overline\pa\bfr,
    &
    \ol Z\CR\widet\omega&=i\,\pa\bfr.
    \label{Z-dr}
  \end{align}
  Moreover,
  \begin{align}
    \iota^{*}dd^{c}\eta^{2}&=0,
    &
    \iota^{*}\big(Z\CR dd^{c}\eta^{2}\big)&=i\,dG,
    &
    Z\CR\ol Z\CR dd^{c}\eta^{2}&=2i.
    \label{eta-square-identities}
  \end{align}
\end{lem}

\begin{proof}
  Since $\eta=\log(\bfr/r)=\log\bfr-G$, we have $\iota^{*}\eta=-G$.
  Then
  \begin{align*}
    \iota^{*}d\eta&=d\iota^{*}\eta=-dG,\\
    \iota^{*}d^{c}\eta&=0,
  \end{align*}
  which proves \eqref{d-log-zz}.  The first equation in \eqref{iota-dr} follows from
  $\iota^{*}d\bfr=d\iota^{*}\bfr=d(1)=0$.
  For the second equation in \eqref{iota-dr}, note first that \eqref{d-log-zz} gives
  \[
    \iota^{*}\pa\eta=\iota^{*}\overline\pa\eta=-\frac{1}{2}dG.
  \]
  Using $\log\bfr=\eta+G$ and $\iota^{*}\bfr=1$, we then get
  \[
    \iota^{*}\pa\bfr
    =\iota^{*}(\pa\eta+\pa G)=-i\,d^{c}G,
    \qquad
    \iota^{*}\overline\pa\bfr
    =\iota^{*}(\overline\pa\eta+\overline\pa G)=i\,d^{c}G.
  \]
  This proves the second equation in \eqref{iota-dr}.  Consequently,
  \[
    \iota^{*}\widet\omega=-i\,\iota^{*}\pa\overline\pa\bfr
    =-i\,d\iota^{*}\overline\pa\bfr=dd^{c}G=\omega,
  \]
  which proves \eqref{iota-omega}.  Since $\bfr\in\wE(1)$,
  \[
    Z\CR\pa\conj\pa\bfr=\conj\pa\bfr,
    \qquad
    \ol Z\CR\pa\conj\pa\bfr=-\pa\bfr.
  \]
  These identities imply \eqref{Z-dr}.
  The identities \eqref{Z-eta} follow directly from the local expression for $\eta$.
  Since $dd^{c}\eta=0$, we have $dd^{c}\eta^{2}=2d\eta\wedge d^{c}\eta$; combining this with
  \eqref{d-log-zz} and \eqref{Z-eta} gives \eqref{eta-square-identities}.
\end{proof}

\begin{proof}[Proof of Proposition~\ref{pull-back-prop}]
  Set
  \[
    \mathcal C\alpha=Z\CR(\ol Z\CR\alpha).
  \]
  Using \eqref{Z-dr} and \eqref{iota-dr}, for every $q\ge1$ we have
  \begin{equation}\label{double-contraction-omega}
    \iota^*\mathcal C(\widet\omega^q)=qi\,\omega^{q-1}.
  \end{equation}
  Set
  \[
    \widet\alpha_j=F(\widet R)\wedge dd^c\widet u_j,
    \qquad j=f,Q.
  \]
  The Lefschetz formula, applied to $\widet\alpha_j$, gives
  \begin{equation}\label{Ij-Lefschetz}
    \widet\alpha_j\wedge\widet\omega^p
    =c_{n,k}\big(\widet\Lambda^{k+1}\widet\alpha_j\big)
    \widet\omega^{n+2}
    =c_{n,k}\widet I_j\widet\omega^{n+2},
  \end{equation}
  where
  \[
    c_{n,k}=\frac{(n-k+1)!}{(k+1)!(n+2)!}.
  \]

  For $j=f$, contractions by $Z$ and $\ol Z$ annihilate
  $F(\widet R)\wedge dd^c\widet f$.  Hence \eqref{double-contraction-omega}
  and \eqref{ddcf-varphi} give
  \[
    \iota^*\mathcal C(\widet\alpha_f\wedge\widet\omega^p)
    =p\,i\,dd^c\wf\wedge F(W)\wedge\omega^{p-1}
    =p\,i\,\psi_f\omega^{n+1}.
  \]

  For $j=Q$, \eqref{eta-square-identities} gives
  \[
    \iota^*\mathcal C(\widet\alpha_Q\wedge\widet\omega^p)
    =2i\big(\omega^p+p\,dG\wedge d^cG\wedge\omega^{p-1}\big)\wedge F(W).
  \]
  Since
  \[
    \left(r^{-1}dd^c r\right)^p
    =\omega^p+p\,dG\wedge d^cG\wedge\omega^{p-1},
  \]
  equation \eqref{ddc-log-log} implies
  \[
    \iota^*\mathcal C(\widet\alpha_Q\wedge\widet\omega^p)
    =p\,i\,\psi_Q\omega^{n+1}.
  \]
  Finally, the right-hand side of \eqref{Ij-Lefschetz} is, by
  \eqref{double-contraction-omega},
  \[
    (n+2)i\,c_{n,k}(\iota^*\widet I_j)\omega^{n+1}.
  \]
  Since
  \[
    (n+2)c_{n,k}=p\,a_{n,k},
  \]
  this proves \eqref{pull-back-Ij} in both cases.
\end{proof}

Since $\widet I_j$ has weight $-k-1$,
\eqref{pull-back-Ij} and \eqref{homogeneous-extension-convention} give
\[
  \psi_j=a_{n,k}\iota^*\widet I_j=r^{k+1}\varphi_j,\qquad
  \varphi_j=a_{n,k}\zeta^*\widet I_j.
\]
Thus $\varphi_j$ is smooth up to $M$ and its homogeneous extension is
\begin{equation}\label{varphi-Ij}
  \widet\varphi_j=a_{n,k}\widet I_j,\qquad j=f,Q.
\end{equation}
We can now write \eqref{Delta-equation} as
\begin{equation}\label{Delta-equation-phi}
  -\Delta(A_j+B_jr^{n+1}\log r)=r^{k+1}\varphi_j+O(r^{n+2}\log r)
\end{equation}
with $A_j,B_j\in C^{\infty}(\ol \Omega)$ such that $A_j=O(r)$.
Here $A_j$ is the smooth part, determined successively by solving
$-\Delta A_j=r^{k+1}\varphi_j+O(r^{n+1})$ to order $n+1$, and $B_j$ is the
coefficient of the first logarithmic term needed to improve the error
to $O(r^{n+2}\log r)$.  Given $\varphi_j$, the existence and uniqueness of
$A_j\mod O(r^{n+1})$ and $B_j\mod O(r)$ have been proved in
\cite[Thm.~3.5]{Take23}.
From the following proposition onward, we omit the subscript $j$ from $\varphi_j$,
$A_j$, and $B_j$.

\begin{prop}\label{prop-ambient-log-coefficient}
  Let $k\in\{0,1,\dots,n\}$. Suppose that $A,B,\varphi\in C^{\infty}(\ol\Omega)$,
  with $A|_M=0$, satisfy
  \[
    -\Delta(A+B\, r^{n+1}\log r)=r^{k+1}\varphi+O(r^{n+2}\log r).
  \]
  Let $\widet\varphi\in\wE(-k-1)$ and $\widet B\in\wE(-n-1)$ denote the
  homogeneous extensions of $\varphi$ and $B$ defined by \eqref{homogeneous-extension-convention}.  Then
  \[
    \widet B=-\frac{k!}{(n+1)!(n-k)!}
    \widet\Delta^{n-k}\widet\varphi+O(\bfr).
  \]
\end{prop}

\begin{proof}
  The zero boundary condition and the indicial roots $0,n+1$ give
  \[
    A=O(r^{k+1}),\quad -\Delta A=r^{k+1}\varphi+O(r^{n+1}).
  \]
  Lift the equations to the ambient space, with $\widet A\in\wE(0)$
  the pull-back of $A$ and $\widet\varphi,\widet B$ as in the statement.
  Since $\Delta u=\bfr\widet\Delta u$ for $u\in\wE(0)$, we have
  \begin{align}
    \widet A=O(\bfr^{k+1}),\quad
    -\widet\Delta\widet A&=\bfr^k\widet\varphi+O(\bfr^n),\notag\\
    \label{wtDelta-B-eq}
    -\widet\Delta(\widet A+\widet B\bfr^{n+1}\log r)
      &=\bfr^k\widet\varphi+O(\bfr^{n+1}\log r).
  \end{align}
  The commutator is
  \begin{equation}\label{ambient-laplacian-commutator}
    [\widet\Delta,\bfr^q]
      =-\bfr^{q-1}q(q+n+1+Z+\conj Z).
  \end{equation}
  In particular, a smooth term $\bfr^{n+1}C$ of weight zero contributes
  only $O(\bfr^{n+1})$ to its ambient Laplacian.  Such a term does not
  affect the coefficient $\widet B|_{\calN}$.

  First suppose that $k<n$.  Modulo $O(\bfr^{n+1})$, choose
  \[
    \widet A=\sum_{j=k+1}^n\bfr^j\widet A_j,
    \qquad\widet A_j\in\wE(-j).
  \]
  Put $\gamma_j=j(n+1-j)$ and set
  \[
    \widet A_{k+1}=\frac{\widet\varphi}{\gamma_{k+1}},\qquad
    \widet A_j=\frac{\widet\Delta\widet A_{j-1}}{\gamma_j}
    \quad(k+2\leq j\leq n).
  \]
  Equation \eqref{ambient-laplacian-commutator} then gives
  \[
    -\widet\Delta\widet A
      =\bfr^k\widet\varphi
       +C_k\bfr^n\widet\Delta^{n-k}\widet\varphi
       +O(\bfr^{n+1}),\qquad
    C_k=-\frac{1}{\gamma_{k+1}\cdots\gamma_n}.
  \]
  On the other hand,
  \[
    -\widet\Delta(\widet B\bfr^{n+1}\log r)
      =-(n+1)\bfr^n\widet B+O(\bfr^{n+1}\log r).
  \]
  Thus the residual in \eqref{wtDelta-B-eq} is
  \[
    -\widet\Delta(\widet A+\widet B\bfr^{n+1}\log r)
      -\bfr^k\widet\varphi
    =\bigl(C_k\widet\Delta^{n-k}\widet\varphi
            -(n+1)\widet B\bigr)\bfr^n
       +O(\bfr^{n+1}\log r).
  \]
  Since
  \[
    \gamma_{k+1}\cdots\gamma_n=\frac{n!}{k!}(n-k)!,
  \]
  its vanishing to the required order is precisely the formula in the
  statement.

  If $k=n$, the zero boundary condition gives $A=O(r^{n+1})$ and
  $\Delta A=O(r^{n+2})$.  Comparing the coefficient of $\bfr^n$ in
  \eqref{wtDelta-B-eq} directly gives
  \[
    -(n+1)\widet B=\widet\varphi+O(\bfr).
  \]
  This is the same formula with $n-k=0$ and requires no division by
  $\gamma_{n+1}=0$.
\end{proof}

\begin{proof}[Proof of Theorem~\ref{thm-ambient-Bj}]
  Applying Proposition~\ref{prop-ambient-log-coefficient} to
  \eqref{Delta-equation-phi} and using \eqref{varphi-Ij}, we obtain
  \[
    \widet B_j
    =-\frac{k!}{(n+1)!(n-k)!}\widet\Delta^{n-k}
    \widet\varphi_j+O(\bfr).
  \]
  The identity
  \[
    \frac{k!}{(n+1)!(n-k)!}
    a_{n,k}
    =\frac{1}{(k+1)((n+1)!)^2}
  \]
  then gives \eqref{ambient-Bj}.
\end{proof}

\begin{rem}
  The trace
  \[
    \tau_1(\widet R)=\tr(i\widet R)
  \]
  is the Ricci form of the ambient metric.  It vanishes along $\calN$
  only to finite order, and the first nonvanishing term in the normal
  direction is given by the obstruction function $\calO$.  Thus a factor
  $\tau_1(\widet R)$ cannot be omitted in general before applying powers of
  $\widet\Delta$, and we keep all Ricci terms in the variation
  formulas.  In Section~\ref{sec-variation-T1}, we show by using Stokes'
  theorem that terms divisible by $\tau_1$ do not contribute to the
  first variation of $\calI_F$.
\end{rem}

\subsection{Change of pseudo-Einstein scale}\label{subsec-Q-prime-transformation}
For a CR pluriharmonic function $f$ on $M$, we identify $f$ with its
pluriharmonic extension and define
\[
 P'_{F,\theta}f=-\zeta^*\widet P_F(\eta f).
\]
Let $\hat\theta=e^\Upsilon\theta$ be pseudo-Einstein.  We identify the
scale $\Upsilon$ with its pluriharmonic extension, so $\Upsilon^2$
denotes the square of this harmonic extension.  Since $\hat r=e^\Upsilon r$, we have
$\hat\eta=\eta-\Upsilon$.  Expanding $\widet P_F((\eta-\Upsilon)^2)$
with respect to $\theta$ gives
\[
 e^{(n+1)\Upsilon}Q'_{F,\hat\theta}
 =Q'_{F,\theta}+2P'_{F,\theta}\Upsilon
                +\zeta^*\widet P_F(\Upsilon^2).
\]
This is Takeuchi's transformation law \cite[Prop.~6.4]{Take23}.
Replacing $\Upsilon$ by $s\Upsilon$ and comparing the coefficients of
$s$, we see that $P'_{F,\theta}$ is $(-1)^{n+1}\frac{(n+1)^2}{2}$ times
Takeuchi's $P_F$-prime operator \cite[Def.~5.2]{Take23}, as in
Remark~\ref{rem-Q-prime-normalization}.  For $F=1$, it is a constant
multiple of the $P$-prime operator \cite{CaY,H2}.

\section{Variation formulas for moving domains}\label{sec-moving-domains}

We first collect variation formulas for integrals over a moving strictly
pseudoconvex domain and for the curvature.

\subsection{Hamiltonian flow}\label{subsec-Hamiltonian-flow}
Let $M_t$, $t\in(-1,1)$, be a smooth family of strictly pseudoconvex real
hypersurfaces in a complex manifold $X$.  Set $\calN_t=\pi^{-1}(M_t)$ and
choose a smooth family of Fefferman defining functions $\bfr_t$ and
ambient metrics $\widet g_t=\widet g[\bfr_t]$.  We omit the subscript
$t=0$ and use a dot for the ordinary parameter derivative.

For a complex-valued $F_t\in\widet\calE(1)$ with
$\re F_t=-\dot\bfr_t$, define
\[
  Y_t=-\re\bigl((F_t)^A\pa_A\bigr),
\]
where indices are raised using $\widet g_t$.  The minus sign is required
by our convention $\widet g_{A\bar B}=-\pa_{A\bar B}\bfr$.
Indeed, for the Euler field $Z$,
\[
  \bfr_A\widet g^{A\bar B}=-\bar Z^{\bar B},\qquad
  F^A\bfr_A=-F,\qquad Y\bfr=\re F=-\dot\bfr.
\]
Extend $Y_t$ without changing it near $\calN_t$ and let $\Phi_t$ be its
isotopy.  The field is dilation invariant, so $\Phi_t$ induces an isotopy
$\underline\Phi_t$ on $X$, generated by $\underline Y_t=\pi_*Y_t$.
Writing $\boldsymbol\vartheta_t=d^c\bfr_t$, one has
\[
  Y_t\CR d\boldsymbol\vartheta_t
    =d^c\re F_t+\tfrac12d\im F_t,\qquad
  \boldsymbol\vartheta_t(Y_t)=-\tfrac12\im F_t.
\]
Cartan's formula and $\re F_t=-\dot\bfr_t$ therefore give
\[
  \bfr_t\circ\Phi_t=\bfr,\qquad
  \Phi_t^*\boldsymbol\vartheta_t=\boldsymbol\vartheta
\]
near the boundary.  In particular, $\underline\Phi_t$ maps $M$ to $M_t$.

For the calculations below we fix a flat metric $\widet h$ on $K_X$
in a neighborhood of $M$ in $X$ and set $r_t=\bfr_t\widet h^{-1/(n+2)}$.
We justify this reduction in Section~\ref{sec-variation-generalized-Q-prime}.
On $\calN$, the boundary-frame expression is
\[
  Y=-\re\bigl(\widet g^{A\bar B}(Z_{\bar B}F)Z_A\bigr)
   =|z^0|^{-2}\re\bigl((\kappa F+\bar\xi F)Z_0
                         +F\xi-F^\alpha Z_\alpha\bigr).
\]
For real normal deformations we henceforth take $F_t=-\dot\bfr_t$.
Writing $F=|z^0|^2\underline F$, so $\underline F=-\dot r$, gives
\[
  \underline Y=\re(-\dot r\xi+\dot r^\alpha Z_\alpha)
  \quad\text{on }M.
\]
Equivalently, the ambient generator in this real case is
$Y=\re((\dot\bfr)^A\pa_A)$.

The flow $\underline\Phi_t$ need not preserve the level sets
$\{r=\epsilon\}$ for $\epsilon>0$.
Indeed, since $\bfr=|z^0|^2r$ and $\Phi_t$ preserves $\bfr$, we have
\[
  \dot r+\underline Y r=-r\,Y\log|z^0|^2,
\]
which vanishes on $M$ but need not vanish on $\{r=\epsilon\}$.
For the integrals over $\{r_t>\epsilon\}$, we use another isotopy, which
preserves these level sets.

\subsection{Variation of volume-form integrals}
Let $\varphi_t$ be a smooth family of top-degree forms on $\Omega_t$.
Write $\Omega_t^\epsilon=\{r_t>\epsilon\}$ and
$\Omega^\epsilon=\Omega_0^\epsilon$.  Choose a smooth transverse field
$N_t$ in a collar with $N_t r_t=1$ and put
\begin{equation}\label{cutoff-preserving-field}
  X_t=\underline Y_t-
       (\dot r_t+\underline Y_t r_t)N_t.
\end{equation}
Then $X_t r_t=-\dot r_t$ in the collar and
$X_t|_{M_t}=\underline Y_t|_{M_t}$.  Extend $X_t$ smoothly to the interior
and denote its isotopy by $\Xi_t$.  For sufficiently small $\epsilon$,
\[
  \Xi_t(\Omega^\epsilon)=\Omega_t^\epsilon,\qquad
  \int_{\Omega_t^\epsilon}\varphi_t
     =\int_{\Omega^\epsilon}\Xi_t^*\varphi_t.
\]
Differentiating this in $t$ and using Cartan's formula, we obtain
\begin{equation}\label{general-variation}
  \delta_0\int_{\Omega_t^\epsilon}\varphi_t
    =\int_{\pa\Omega^\epsilon}X\iprod\varphi
      +\int_{\Omega^\epsilon}\dot\varphi.
\end{equation}

\subsection{Variation of the curvature}

The motion of the domain is accounted for by the boundary term in
\eqref{general-variation}, which we evaluate in
Lemma~\ref{lem:fp-variation}.  Throughout
this subsection we work in a collar of $M$ and use dots for ordinary
$t$-derivatives at $t=0$ with the point fixed.  For $G_t=\log r_t$, we have
\[
  \dot r=\left.\frac{d}{dt}\right|_{t=0}r_t,
  \qquad
  \dot G=\left.\frac{d}{dt}\right|_{t=0}G_t=\frac{\dot r}{r}.
\]

Recall that
\[
  g_{a\ol b}=-\pa_{a\ol b}G,\quad
  \Gamma_{ab}{}^{c}=g^{c\ol d}\pa_{a}g_{b\ol d}, \quad
  R_{a\ol c b}{}^{d}=-\pa_{\ol c}\Gamma_{ab}{}^{d}.
\]
Hence $\dot g_{a\ol b}=-\nabla_{a\ol b}\dot G$ and
$\dot g^{a\ol b}=\nabla^{a\ol b}\dot G$.  Differentiating the Christoffel
symbols gives
\[
  \dot \Gamma_{ab}{}^{c}=g^{c\ol d}(\pa_{\ol d e}\dot G\cdot \Gamma_{ab}{}^{e}-\pa_{ab\ol d}\dot G)
  =-\nabla_{ab}{}^{c}\dot G
\]
and
\[
  \dot R_{a\ol c b}{}^{d}=\nabla_{\ol c ab}{}^d\dot G.
\]
Let $\psi_{a}{}^{b}=\Gamma_{ac}{}^{b}dz^{c}$ be the Chern connection form of
$g$, and let
$\Psi_{a}{}^{b}=R_{a}{}^{b}{}_{c\ol d}dz^{c}\wedge dz^{\ol d}$ be its
curvature.  Viewing $\dot G_{a}{}^{b}:=\nabla_{a}{}^{b}\dot G$ as a section of
$\End(T^{1,0}X)$ and writing $\bar\pa^\nabla$ for the $(0,1)$ part of
$d^\nabla$, we get
\[
  \dot\psi_{a}{}^{b}=-\nabla_{c}\dot G_{a}{}^{b}\,dz^{c},\qquad
  \dot\Psi_{a}{}^{b}=\bar\pa^\nabla\dot\psi_{a}{}^{b}.
\]
Since $W$ is the $(1,1)$ part of the curvature $\overline\Psi$ of the
renormalized connection, \eqref{olGamma} gives
\begin{equation}\label{dotW-local-formula}
  \dot W_{a}{}^{b}
  =\bar\pa^\nabla\dot{\overline\psi}_{a}{}^{b}
  =\bar\pa^\nabla\bigl(
    -\nabla_c\dot G_a{}^b\,dz^c
    +\delta_a{}^b\,\pa\dot G+\dot G_a\,dz^b\bigr).
\end{equation}

The variation of a characteristic form is exact by the
Chern--Weil transgression formula.  We give here an explicit primitive,
which is needed below.
For $(n+1)\times(n+1)$ matrices, we define $F'$ by the same formula
as before Theorem~\ref{thm-introduction-generalized-variation}, with lowercase indices running from $1$ to $n+1$.

\begin{lem}\label{lem-variation-characteristic-form}
  Let $F$ be a $\tau_1$-free homogeneous polynomial of degree
  $2\leq k\leq n+1$.  Then
  \begin{equation}\label{var-char-form}
    \delta_{0}F(W_t)
    =-dd^{c}\Big(
      \dot G_{a}{}^{b}F'_{b}{}^{a}(W)-
      \dot G F'_{a}{}^{a}(W)\Big).
  \end{equation}
\end{lem}

\begin{proof}
  The chain rule gives
  \[
    \delta_{0}F(W_t)=i\,\dot W_{a}{}^{b}\wedge F'_{b}{}^{a}(W).
  \]
  Since $F'(W)$ is a polynomial combination of positive powers of
  $iW$, its wedge contraction with $dz^a$ vanishes by the algebraic
  Bianchi identity.  Thus the term
  $\dot G_a\,dz^b$ in \eqref{dotW-local-formula} drops out upon contraction
  with $F'_b{}^a$.  The Bianchi identity for the exterior covariant
  derivative gives
  \[
   i\dot{\overline\psi}_a{}^b\wedge F'_b{}^a
   =-i\pa\bigl(\dot G_a{}^bF'_b{}^a-\dot G F'_a{}^a\bigr).
  \]
  Taking the $(k,k)$ component of the exterior derivative and using
  $dd^c=-i\pa\bar\pa$, we obtain \eqref{var-char-form}.
\end{proof}

\section{Variation of renormalized characteristic integrals}
\label{sec-variation-generalized-Q-prime}

We first reduce Theorem~\ref{thm-introduction-generalized-variation},
as well as its extensions to $F=1$ and to polynomials $F$ divisible by
$\tau_1$ (Remark~\ref{rem:volume-variation} and
Proposition~\ref{prop:tau-one-vanishing}), to the case of a fixed flat metric
on $K_X$ near $M$ in $X$.  Choose a smooth family of defining functions
$\rho_t$ positive in $\Omega_t$ and put $\Omega_{t,s}=\{\rho_t>s\}$.
For small $|t|$ the levels $0\leq s<s_0$ form a collar of strictly
pseudoconvex hypersurfaces.  For each $t$, choose a flat metric on
$K_X$ in an inner collar of $M_t$.  It extends to $0\leq\rho_t<s_0$.
Indeed, in a holomorphic frame its logarithm is locally the real part
of a holomorphic function.  If continuation stopped at a level
$s<s_0$, Levi's extension theorem would extend these functions across
the level from the strictly pseudoconcave side.  The extensions give
a flat metric across the whole level by uniqueness and compactness.

Fix $0<s<s_0$.  For $t$ close to $t_0$, $\pa\Omega_{t,s}$ lies in
$0<\rho_{t_0}<s_0$.  By the independence of $\calI_F$ from the flat
metric, we can thus apply the variation formula with the metric at
$t_0$ fixed.  Integrate in $t$ and let $s\downarrow0$.  At each
endpoint, the cutoff expansion with the metric there fixed gives
$\calI_F(\Omega_{t,s})\to\calI_F(\Omega_t)$.  On the right-hand side
of \eqref{introduction-generalized-variation}, Fefferman's construction
with parameters gives a smooth family $\bfr_{t,s}$ with
$\bfr_{t,0}=\bfr_t$, since terms of order $n+3$ and higher are
arbitrary.  Thus the integrand is smooth up to $s=0$.
Differentiating the limiting identity in $t$ gives the formula.

\subsection{Proof of Theorem~\ref{thm-introduction-generalized-variation}}

We express the first variation as a logarithmic coefficient, using
Lemma~\ref{lem:fp-variation} even for $k=n+1$, when the integral
converges but the moving boundary still contributes.
Using a fixed cutoff in a collar of $M$, we arrange that
$r_t=r_0$ near the inner boundary of the collar.  The cutoff varies
only on a compact subset of $\Omega$ where $-\log r_0$ is strictly
plurisubharmonic.  Thus $-\log r_t$ remains strictly plurisubharmonic
there for small $|t|$.  We take the renormalized connection of this
metric throughout the collar and keep both $r_t$ and the connection
fixed in the rest of the domain.

The cases $F=1$ and $F$ divisible by $\tau_1$ are treated in
Remark~\ref{rem:volume-variation} and
Proposition~\ref{prop:tau-one-vanishing}.  We assume that $F$ is
$\tau_1$-free and set $p=n-k+1$.

\subsubsection{Logarithmic integration by parts}

We use the complex orientation to identify volume densities with top-degree
forms.  Since logarithmic coefficients depend only on the germ at $M$,
we may compute them in the collar.  For volume densities $I$ and $J$ with pole-type
singularities at the boundary, write
\[
  I\sim J \quad\text{if and only if}\quad \lint_{\Omega} I=\lint_{\Omega} J.
\]
\begin{lem}\label{lem:lp-ibp}
  The following integration-by-parts formulas hold for objects with at most
  pole-type singularities:
  If $f_{a}$ is a $(1,0)$-covector field, then
  \begin{equation}\label{lp-divergence-zero}
    \nabla^{a}f_{a}\,dv\sim0.
  \end{equation}
  If $u$ is a function and $\psi$ is a volume density, then
  \begin{equation}\label{lp-laplacian-self-adjoint}
    (\Delta u)\psi\sim u\,\Delta\psi,
  \end{equation}
  where $\Delta=g^{a\ol b}\nabla_{a\ol b}$ acts covariantly on densities.
  Finally, if $u$ is a function and $\Phi_{b}{}^{a}$ is an
  $\End(T^{1,0}\Omega)$-valued $(k-1,k-1)$-form, then
  \begin{equation}\label{lp-ibp-covariant}
    \omega^{n-k+2}\wedge(\nabla_{a}{}^{b}u)\Phi_{b}{}^{a}
    \sim
    u\,\omega^{n-k+2}\wedge\nabla^{b}{}_{a}\Phi_{b}{}^{a}.
  \end{equation}
\end{lem}

\begin{proof}
  For the divergence formula, raise the index of $f_a$ to obtain the
  complex vector field $V^{\bar b}=g^{a\bar b}f_a$.  Metric compatibility
  and the ordinary divergence identity give
  \[
    (\nabla^a f_a)\,dv=d(\iota_Vdv).
  \]
  The boundary integral has a Laurent expansion with no logarithmic term.
  Stokes' theorem therefore proves \eqref{lp-divergence-zero}; compare
  \cite[Lem.~5.2]{HMM}.

  Write $\psi=h\,dv$.  Since $\nabla dv=0$, we have
  $\Delta\psi=(\Delta h)dv$.  Applying \eqref{lp-divergence-zero} and its
  conjugate successively gives
  \[
    (\Delta\psi)u
    =(\Delta h)u\,dv
    \sim -\nabla^{a}u\,\nabla_{a}h\,dv
    \sim h(\Delta u)\,dv
    =\psi\,\Delta u,
  \]
  which proves \eqref{lp-laplacian-self-adjoint}.

  Finally, \eqref{lp-ibp-covariant} follows by applying
  \eqref{lp-divergence-zero} twice and using $\nabla\omega=0$.
\end{proof}

\subsubsection{The variation as a logarithmic coefficient}
\label{subsubsec-unified-cutoff-variation}
All variations of finite parts in this paper follow from the following
lemma.

\begin{lem}\label{lem:fp-variation}
  Let $\varphi_t$ be a smooth family of top-degree forms on $\Omega_t$
  with at most pole-type singularities and smooth Laurent cutoff
  expansions, and put $\varphi=\varphi_0$.  Suppose that
  $\delta_0\varphi_t=dd^c\psi$ for a globally defined $(n,n)$-form
  $\psi$ on $\Omega$ with the same regularity.  Then
  \begin{equation}\label{fp-variation}
    \delta_0\,\fp\int_{\Omega_t}\varphi_t
    =-\lint_\Omega\bigl(\dot G\,\varphi+\omega\wedge\psi\bigr).
  \end{equation}
\end{lem}

\begin{proof}
  Let $X$ be the field in \eqref{cutoff-preserving-field}.  It satisfies
  $Xr=-\dot r$, hence $XG=-\dot G$, in a collar.
  Since the Laurent expansions depend smoothly on the parameter $t$,
  we may take the constant term of \eqref{general-variation} and obtain
  \[
    \delta_0\,\fp\int_{\Omega_t}\varphi_t
    =\fp\int_{\partial\Omega^\epsilon}X\iprod\varphi
      +\fp\int_\Omega dd^c\psi.
  \]
  Since $\varphi$ has top degree, we have $dG\wedge\varphi=0$.
  Contracting it with $X$, we get
  $dG\wedge(X\iprod\varphi)=(XG)\varphi=-\dot G\,\varphi$.
  Hence \eqref{finite-part-boundary-residue} with $\beta=X\iprod\varphi$
  gives
  \begin{equation}\label{unified-moving-boundary-residue}
    \fp\int_{\partial\Omega^\epsilon}X\iprod\varphi
    =-\lint_\Omega \dot G\,\varphi,
  \end{equation}
  and \eqref{eq:top-flux-e4} with $\psi$ in place of $\varphi$ gives
  \[
    \fp\int_\Omega dd^c\psi=-\lint_\Omega\omega\wedge\psi.
  \]
  Adding the two identities proves \eqref{fp-variation}.
\end{proof}

For $F=1$, Section~\ref{subsec-fp-lp} shows that $\calI_1$ is a constant
multiple of $\lp\int_\Omega|dG|^2dv$, and \eqref{fp-variation} is then
equivalent to the variational formula in \cite[Prop.~5.1]{HMM}.

If $\varphi_t$ is smooth up to the boundary, the left-hand side of
\eqref{unified-moving-boundary-residue} is the usual
boundary term $\int_MX\iprod\varphi$.  In this case, the logarithmic
coefficient of $\varphi$ itself vanishes, but that of $\dot G\,\varphi$
does not in general since $\dot G=\dot r/r$ has a pole.

To prove Theorem~\ref{thm-introduction-generalized-variation}, we set
$\varphi=\omega^p\wedge F(W)$ and define in the collar
\[
 S_F=(\nabla_a{}^b\dot G)F'_b{}^a(W)-\dot G F'_a{}^a(W).
\]
By \eqref{var-char-form}, $\delta_0F(W)=-dd^cS_F$.
Since $\omega$ and $F(W)$ are closed in the collar, we have
\begin{equation}\label{unified-integrand-variation}
 \delta_0\varphi=dd^c \psi_F,\qquad
 \psi_F=p\,\dot G\,\omega^{p-1}\wedge F(W)-\omega^p\wedge S_F.
\end{equation}
Here the first term is understood to be zero when $p=0$.
Since $\dot G$ vanishes near the inner boundary of the collar,
$S_F$ and $\psi_F$ extend by zero to the interior.  There
$\delta_0\varphi=0$, so \eqref{unified-integrand-variation} holds on
all of $\Omega$.  Since
$\omega\wedge\psi_F=p\,\dot G\varphi-\omega^{p+1}\wedge S_F$,
Lemma~\ref{lem:fp-variation} gives, for $2\leq k\leq n+1$,
\begin{equation}\label{unified-variation-residue}
 \delta\calI_F
 =-(p+1)\lint_\Omega \dot G\,\omega^p\wedge F(W)
   +\lint_\Omega\omega^{p+1}\wedge S_F.
\end{equation}
In the coefficient $p+1$, the term $p$ comes from the factor $\omega^p$
and the term $1$ from the motion of the boundary.  When $p=0$, only the
latter remains.

\subsubsection{The scalar density and its lift to the ambient space}
We move the two covariant derivatives off $\dot G$ in
\eqref{unified-variation-residue} by using \eqref{lp-ibp-covariant}.
Since
\[
 \omega^{n-k+1}\wedge F=\frac{(n-k+1)!}{k!}\Lambda^kF\,dv,
 \qquad
 \omega^{n-k+2}\wedge H=\frac{(n-k+2)!}{(k-1)!}\Lambda^{k-1}H\,dv
\]
for a $(k-1,k-1)$-form $H$, we obtain
\begin{equation}\label{lower-degree-scalar-density}
 \delta\calI_F=\frac{(p+1)!}{k!}\lint_\Omega \dot G\left(
 -\Lambda^kF+k\Lambda^{k-1}
 (\nabla^a{}_b F'_a{}^b-F'_a{}^a)\right)dv.
\end{equation}
We know that $F(\widet R)=\pi^{*}F(W)$ as $(k,k)$-forms. We apply the
Lefschetz contraction operators associated with $\widet g$ and $g$.
Since
$
\bfr\widet g^{a\ol b}=g^{a\ol b}
$,
we see that
\[
  \bfr^{k}\,\widet\Lambda^{k}\!F(\widet R)=\Lambda^{k}\!F(W)
\]
and
\[
  \bfr^{k-1}\widet\Lambda^{k-1} \Fp_{b}{}^{a}(\widet R)=\Lambda^{k-1} \Fp_{b}{}^{a}(W).
\]
Set
\[
  \Phi_{b}{}^{a}=\Lambda^{k-1}\Fp_{b}{}^{a}(W),\qquad
  \widet\Phi_{B}{}^{A}=\widet\Lambda^{k-1}\Fp_{B}{}^{A}(\widet R).
\]
Since $F$ is $\tau_1$-free, $F'$ is a polynomial combination of
positive powers of $i\widet R$.  Hence
\eqref{wtRABup}--\eqref{wtRAB} imply
\[
  \widet\Phi_0{}^B=0,\qquad
  \widet\Phi_a{}^0=-G_c\widet\Phi_a{}^c.
\]
We show that the tensor obtained by lowering the upper index annihilates
the vertical direction in both indices and is the homogeneous lift of
$\Phi_{a\bar b}$.
To lower the index, we use the ambient metric
\[
  \widet g_{c\bar b}=\bfr(g_{c\bar b}-G_cG_{\bar b}),\qquad
  \widet g_{0\bar b}=-\bfr G_{\bar b}.
\]
Then the term containing $G_cG_{\bar b}$ is canceled by the mixed
component, and we have
\[
  \widet\Phi_{a\bar b}
   =\widet\Phi_a{}^c\widet g_{c\bar b}
     +\widet\Phi_a{}^0\widet g_{0\bar b}
   =\bfr\widet\Phi_a{}^c g_{c\bar b}
   =\bfr^{-(k-2)}\Phi_{a\bar b}.
\]
Also $\widet\Phi_{0\bar B}=\widet\Phi_{A\bar0}=0$, so this is exactly
the lift used in Proposition~\ref{lifting-prop}.
Thus Proposition~\ref{lifting-prop}, applied with weight $k-2$, gives
\[
  \nabla^{a}{}_{b}\Phi_{a}{}^{b}
  =\bfr^{k}\widet\nabla^{B}{}_{A}\widet\Phi_{B}{}^{A}
  -(n-k+2)\Phi_{a}{}^{a}.
\]
Substituting this into \eqref{lower-degree-scalar-density}, we obtain
\begin{align}\label{unified-ambient-residue}
  \delta\calI_F=\frac{(p+1)!}{k!}\lint_\Omega\dot G\big(&
    -k(n-k+3) \bfr^{k-1}\widet\Lambda^{k-1}
      \Fp_{A}{}^{A}(\widet R)\notag\\
    &-\bfr^{k}\widet\Lambda^{k}F(\widet R)\notag\\
    &+k\bfr^{k}\widet\nabla^{B}{}_{A}
      \widet\Lambda^{k-1}\Fp_{B}{}^{A}(\widet R)\big)dv.
\end{align}

\begin{rem}[Polynomials containing $\tau_1$]\label{rem:T1-vertical}
If $F$ contains $\tau_1$, then $F'_0{}^0=\pa F/\pa\tau_1$ and the
lift above fails in general.  For instance, differentiating $\tau_1^2$
gives $2\tau_1 I$, whose trace and divergence contribute
$2n\,\widet\Delta\tau_1$ inside the parentheses in
\eqref{introduction-generalized-density}.  This gives $-2n\,\calV_1$
by \eqref{tc:first-density}, whereas $\calV_{\tau_1^2}=0$.

After differentiation, we may change $F$ and the coefficients of the
positive powers of $i\widet R$ in $F'$ by multiples of $\tau_1$ of
the same degree without affecting \eqref{introduction-generalized-density}.
Indeed, by \eqref{MA-eq}, modulo $O(\bfr^{n+1})$ the form $\tau_1$
is a smooth multiple of $\bfr^n\pa\bfr\wedge\bar\pa\bfr$.
Since $(\pa\bfr)^\sharp=-\bar Z$, $\bar Z\CR\widet R=0$ and
$\bar Z\bfr=\bfr$, complete contraction of the form indices of
each added term gives $O(\bfr^{n+1})$.
For a term added to $F'$, write this contraction as
$\bfr^{n+1}U_B{}^A$.  Then $\bfr_A U_B{}^A=0$ by \eqref{wtRAB}, so
\[
 \widet\nabla_A(\bfr^{n+1}U_B{}^A)
 =\bfr^{n+1}\widet\nabla_A U_B{}^A.
\]
Thus the double divergence and the Laplacian of the trace are
$O(\bfr^n)$.  Since $\widet\Lambda$ is parallel, we may contract
before differentiating.  By \eqref{ambient-laplacian-commutator},
applying $\widet\Delta^{n+2-k}$ therefore gives $O(\bfr^{k-1})$ for
the change in $F$ and $O(\bfr^{k-2})$ for the change in $F'$.  The
latter occurs only for $k\ge3$, so both vanish on $\calN$.
\end{rem}
\subsubsection{Inductive step on the integration by parts}

\begin{lem}\label{lem:residue}
  Let $k\in\{1,2,\dots,n+2\}$.
  Let $\varphi\in C^{\infty}(\ol\Omega)$ satisfy
  $\varphi=O(r^{k})$.  Set
  $\widet\varphi=\bfr^{-k}\varphi\in\wE(-k)$.  Then
  \begin{equation}\label{lpGphi}
    \lint_{\Omega}\dot G\,\varphi\,dv
    =B_{k}\int_{\pa\Omega}\dot\bfr\,
    \widet\Delta^{n-k+2}\widet\varphi,
  \end{equation}
  where
  \[
    B_{k}=-\frac{k!}
    {n!(n+2)!(n-k+2)!}.
  \]
\end{lem}

\begin{proof}
  We first record two identities used in the integration by parts.  The linearized
  Monge--Amp\`ere equation \cite[Lem.~5.3, (5.4)]{HMM}, together with the computation immediately following it, gives
  \begin{equation}\label{linearized-MA-dotG}
    (n+2-\Delta)\dot G=(n+2)\dot\bfr\calO \bfr^{n+1}+O(r^{n+2}).
  \end{equation}
  Also, \eqref{wtDelta-Delta} gives
  \begin{equation}\label{Delta-u}
    \Delta u=\bfr^{1-w}\widet\Delta(\bfr^{w} u)+w(n+1+w)u.
  \end{equation}
  Temporarily let $\varphi\in C^{\infty}(\ol\Omega)$ satisfy $\varphi=O(r)$ and
  suppose that $\bfr^{w}\varphi$ extends smoothly as an element of $\wE(w)$.
  Here $w\in\bZ$ may be negative; in that case, this condition requires the
  vanishing of $\varphi$ to cancel the pole of $\bfr^{w}$.
  After restriction to $\Omega$, the right-hand side of
  \eqref{linearized-MA-dotG}, multiplied by $\varphi$, is $O(r^{n+2})$.  Since
  $dv=O(r^{-n-2})\,dr\wedge\th\wedge(d\th)^n$, the form
  $((n+2-\Delta)\dot G)\varphi\,dv$ is smooth up to the boundary and therefore
  contributes no logarithmic term.  Hence
  \[
    \big((n+2-\Delta)\dot G\big)\varphi\,dv\sim0.
  \]
  Using \eqref{lp-laplacian-self-adjoint} and \eqref{Delta-u}, we obtain
  \[
    \begin{aligned}
      (n+2)\dot G\varphi\,dv
      &\sim \Delta\dot G\,\varphi\,dv
      \sim \dot G\,\Delta\varphi\,dv \\
      &=\dot G\bigl(\bfr^{1-w}\widet\Delta(\bfr^{w}\varphi)
      +w(n+1+w)\varphi\bigr)dv.
    \end{aligned}
  \]
  Thus
  \[
    (1-w)(n+w+2)\dot G\varphi\,dv
    \sim\dot G\,\bfr^{1-w}\widet\Delta(\bfr^{w}\varphi)\,dv.
  \]
  Set $w=-k$.  The hypothesis $\varphi=O(r^{k})$ ensures the required smooth
  extension at the first step, and this property is preserved under the
  iteration.  Iterating this identity
  $n-k+2$ times (zero times if $k=n+2$) gives the coefficient
  \[
    \prod_{j=0}^{n-k+1}(k+j+1)(n-k-j+2)
    =-\frac{1}{n!B_k}.
  \]
  Therefore
  \[
    -\frac{1}{n!B_k}\dot G\varphi\,dv
    \sim\dot G\,\bfr^{n+2}\widet\Delta^{n-k+2}(\bfr^{-k}\varphi)\,dv.
  \]
  We now apply this with the function in the statement, so that
  $\bfr^{-k}\varphi=\widet\varphi$.  Then
  \[
    \bfr^{n+2}\widet\Delta^{n-k+2}(\bfr^{-k}\varphi)
    =r^{n+2}\zeta^{*}(\widet\Delta^{n-k+2}\widet\varphi),
  \]
  and since $\dot G=\dot\bfr/\bfr=\dot r/r$ and
  $dv=-\frac{1}{n!}r^{-n-2}dr\wedge\th\wedge(d\th)^n+O(r^{-n-1})$, we get
  \[
    \dot G\,\bfr^{n+2}\widet\Delta^{n-k+2}(\bfr^{-k}\varphi)\,dv
    \sim-\frac{1}{n!}\dot r\,\zeta^{*}
    (\widet\Delta^{n-k+2}\widet\varphi)\frac{dr}{r}\wedge\th\wedge(d\th)^n.
  \]
  Taking logarithmic coefficients and using the definition of $B_k$ proves
  \eqref{lpGphi}.
\end{proof}

\begin{rem}
By \eqref{Delta-u} with $w=1$, $(n+2-\Delta)\dot G=-\widet\Delta\dot\bfr$.
Thus \eqref{linearized-MA-dotG} says that $\dot\bfr$ is ambient harmonic
modulo $O(\bfr^{n+1})$, and Lemma~\ref{lem:residue} can be regarded as
Green's formula for $\widet\Delta$, in which each step moves one
$\widet\Delta$ to $\widet\varphi$.  The factor
$(1-w)(n+w+2)=(n+2)-w(n+1+w)$ is the difference between the eigenvalue
$n+2$ of $\dot G$ and the constant $w(n+1+w)$ in \eqref{Delta-u}, and
$-1/(n!B_k)$ is the product of these factors for
$w=-k,-k-1,\ldots,-n-1$.
\end{rem}

For the trace term in \eqref{unified-ambient-residue}, we apply
\eqref{lpGphi} with $k-1$, while for the other two terms we apply it
with $k$.  We may apply the lemma also for $k=n+1$.  Since
\[
  k(n-k+3)B_{k-1}=B_k,
  \qquad
  \frac{(n-k+2)!}{k!}B_k
  =-\frac{1}{n!(n+2)!},
\]
the trace term has one more $\widet\Delta$ than the other two terms.
Substituting these into \eqref{unified-ambient-residue}, we obtain
\eqref{introduction-generalized-variation} with
\eqref{introduction-generalized-density}.  This completes the proof of
Theorem~\ref{thm-introduction-generalized-variation}.

The formula \eqref{introduction-generalized-density} involves jets of
$\bfr$ of high order, which are not determined by $M$.  However, the
variation formula shows that $\calV_F$ does not depend on this
ambiguity.  See \cite{Graham-SBI,H01} for the construction of local CR
invariants in terms of the ambient metric.

\begin{lem}\label{lem:VF-invariance}
  Let $F$ be a $\tau_1$-free homogeneous polynomial of degree
  $2\leq k\leq n+1$.  Then
  $\calV_F$ on $M$ does not depend on the choice of the Fefferman
  defining function $\bfr$ modulo $O(\bfr^{n+3})$.  Consequently,
  $\calV_F$ is a local CR invariant density in $\calE(-n-2)$.
\end{lem}

\begin{proof}
  It suffices to work on the inner levels above and pass to the limit,
  so we may assume that $K_X$ has a flat metric on a neighborhood
  of $M$ in $X$.
  Let $\bfr'=\bfr+\bfr^{n+3}a$ with $a\in\wE(-n-2)$ be another
  Fefferman defining function of $\Omega$.  For a deformation
  $\Omega_t$ with Fefferman defining functions $\bfr_t$, the functions
  $\bfr'_t=\bfr_t+\bfr_t^{n+3}a$ are again Fefferman defining
  functions.  Theorem~\ref{thm-introduction-generalized-variation} holds
  for both choices, and $\calI_F(\Omega_t)$ does not depend on the
  choice.  Since $\dot\bfr'-\dot\bfr=O(\bfr^{n+2})$, the two normal
  speeds agree on $\calN$, and hence
  $\int_M\dot\bfr\,(\calV_F-\calV_F')=0$.  For $\Omega_t=\{r+tf>0\}$,
  the normal speed $\dot\bfr|_{\calN}$ is the density in $\calE(1)$
  given by $f$, which is arbitrary.  Therefore $\calV_F=\calV_F'$ on
  $M$.  The function $a$ is arbitrary, so the value of $\calV_F$ at
  $p\in M$ is determined by the germ of $M$ at $p$.  Since the
  construction is natural under biholomorphisms and homogeneous of
  weight $-n-2$, $\calV_F$ is a local CR invariant density in
  $\calE(-n-2)$.
\end{proof}

\begin{rem}\label{rem:volume-variation}
For $F=1$, the finite part formula \eqref{total-Q-prime-finite-part}
shortens the proof of \cite[(1.8)]{HMM} by avoiding the variation of
$|dG|^2dv$ in \cite[Prop.~5.1]{HMM}.  Indeed,
\eqref{fp-variation} with $\psi=(n+1)\dot G\,\omega^n$ gives
\[
 \delta\calI_1=-(n+2)!\lint_\Omega\dot G\,dv
 =\frac{(n+2)!}{n!}\int_M\dot\bfr\,\calO.
\]
The last equality follows from \eqref{lp-laplacian-self-adjoint},
\eqref{linearized-MA-dotG} and \eqref{lpGphi} with $k=n+2$.
\end{rem}

\subsection{Polynomials divisible by \texorpdfstring{$\tau_1$}{the first trace}}
\label{sec-variation-T1}

For Fefferman's approximate metric, $\tau_1(W)$ can be nonzero.

\begin{prop}\label{prop:tau-one-vanishing}
 Let $F$ be homogeneous of degree $k\leq n+1$ and divisible by $\tau_1$.
 The first variation of $\calI_F$ vanishes for every family in
 Theorem~\ref{thm-introduction-generalized-variation}.
 If $k\leq n$, then $\calI_F(\Omega)=0$.  The same holds for
 $k=n+1$ if $K_X$ admits a flat Hermitian metric on $\ol\Omega$,
 in particular if $\Omega$ is Stein.
\end{prop}

\begin{proof}
  Write $F=\tau_1H$.  Taking the trace in \eqref{WRK} and using the
  formula for $\Ric(\widet g)$ in Section~\ref{sec-ambient-metric},
  we have in the collar
  \[
    \tau_1(W)=\tau_1(R)+(n+2)\omega=dd^cu,
    \qquad u=\log(1+\calO\bfr^{n+2})=O(r^{n+2}).
  \]
  On $M_\epsilon=\{r=\epsilon\}$,
  the tangential restrictions of $d^cu$ and $\tau_1(W)$ are both
  $O(\epsilon^{n+1})$.

  Suppose first that $p=n+1-k>0$.  Since $F(\overline\Psi)$ is closed,
  Stokes' theorem gives
  \[
    \int_{\Omega^\epsilon}\omega^p\wedge F(W)
    =\int_{M_\epsilon}d^cG\wedge\omega^{p-1}\wedge \tau_1(W)\wedge H(W).
  \]
  Here we have used $F(\overline\Psi)=F(W)$ near $M$.
  Both $d^cG$ and $\omega$ restrict to $O(\epsilon^{-1})$ on
  $M_\epsilon$.  Thus the last integral is $O(\epsilon^k)$ and
  \begin{equation}\label{T1-vanishing-Cn}
    \calI_F(\Omega)=0.
  \end{equation}
  Compare \cite{Take24}.

  Now let $k=n+1$ and suppose that $K_X$ admits a flat Hermitian
  metric on $\ol\Omega$.  We may use its restriction to the collar
  to define $r$.  Take local holomorphic frames of $T^{1,0}X$ whose
  determinants are parallel for the dual flat metric.  Then
  $i\tr\overline\psi$ is a global one-form with
  exterior derivative $\tau_1(\overline\Psi)$.  By \eqref{olGamma} and
  \eqref{MA-eq}, it equals $i\pa u$ in the collar.  Thus
  \[
    F(W)=F(\overline\Psi)
    =d\bigl(i\tr\overline\psi\wedge H(\overline\Psi)\bigr)
  \]
  on $\Omega$.  The primitive vanishes on $M$, proving
  \eqref{T1-vanishing-Cn}.

  If $\Omega$ is Stein, extend the flat metric
  $\widet h$ on the collar smoothly to a Hermitian metric $h$ on
  $K_X|_{\ol\Omega}$.  Its Chern curvature $\Theta$ has compact support
  in $\Omega$.  Since $n+1\geq2$, Cartan's theorem B and Serre duality
  give $H^{p,1}_{\bar\pa,c}(\Omega)=0$ for $p=0,1$.  Thus
  $\Theta=\bar\pa\alpha$ for a compactly supported $(1,0)$-form $\alpha$.
  Since $\pa\alpha$ is holomorphic with compact support, it vanishes.
  Applying the case $p=0$ to $\bar\alpha$ gives $\alpha=\pa f$ for
  some $f\in C^\infty_c(\Omega)$.  Since $\Theta$ is purely imaginary,
  $\Theta=\bar\pa\pa\re f$.  Thus $e^{-\re f}h$ is flat and agrees
  with $\widet h$ near $M$.

  For the first variation to vanish when $k=n+1$, flatness on the
  collar suffices.  There we have $F(W)=d\bigl(d^cu\wedge H(W)\bigr)$.
  With the extensions used in the proof of
  Theorem~\ref{thm-introduction-generalized-variation}, the primitive
  is fixed at the inner boundary of the collar and vanishes on $M$.
  Since the connection is fixed off the collar, Stokes' theorem gives
  zero first variation.
\end{proof}

Thus we may take $\calV_F=0$ for $F$ divisible by $\tau_1$.
For any homogeneous $F$ of degree $2\leq k\leq n+1$, linearity gives
$\calV_F=\calV_{F(0,\tau_2,\tau_3,\ldots)}$ in
\eqref{introduction-generalized-variation}.  In
\eqref{introduction-generalized-density} we therefore set $\tau_1=0$
in the polynomial before differentiating it (Remark~\ref{rem:T1-vertical}).

\section{Variation of the total Chern form}
\label{sec-variation-examples}
\label{subsec-total-chern-variation}

\begin{proof}[Proof of Theorem~\ref{thm-takeuchi-domain}]
By Theorem~\ref{thm-introduction-generalized-variation} and the volume
variation formula, the expansion of $\mathcal C$ in the Introduction gives
\begin{equation}\label{tc:total-density}
 \delta_0\mathcal C(\Omega_t)
 =\frac{1}{n!(n+2)!}\int_M\dot\bfr\sum_{j=0}^{n+1}\calV_{\widehat c_j}.
\end{equation}

\begin{lem}\label{lem:chern-density-difference}
 For $2\le j\le n+1$, we have
 \begin{equation}\label{tc:density-difference}
  \calV_{\widehat c_j}=D_j-D_{j-1},\qquad
  D_j=\widet\Delta^{n+2-j}\widet\Lambda^j
  \widehat c_j(\widet R)\big|_{\calN}.
 \end{equation}
\end{lem}

\begin{proof}[Proof of Lemma~\ref{lem:chern-density-difference}]
Let $F_j$ be the $\tau_1$-free part of $\widehat c_j$ and evaluate
all polynomials at $\widet R$.  Then $F_j$ is the coefficient of
$s^j$ in
\[
 \widehat c_0 e^{s\tau_1}\det(I-is\widet R),
 \qquad \widehat c_0=(-2\pi)^{-n-1}.
\]
Differentiating with respect to $i\widet R$ shows that $F'_j$ is
the coefficient of $s^{j-1}$ in
\[
 \widehat c_0 e^{s\tau_1}
 \bigl(\det(I-is\widet R)I-\operatorname{adj}(I-is\widet R)\bigr).
\]
Here $\operatorname{adj}X$ denotes the adjugate of $X$, so that
$X\operatorname{adj}X=(\det X)I$.  Thus the difference in parentheses
is $-is\widet R\operatorname{adj}(I-is\widet R)$.
By Remark~\ref{rem:T1-vertical} we may now drop the factor
$e^{s\tau_1}$ in both expressions.  In
\eqref{introduction-generalized-density} we may therefore use
$\widehat c_j$ and $\widehat c_{j-1}I-H_{j-1}$ in place of $F_j$
and $F'_j$, where $H_q$ is the coefficient of $s^q$ in
$\widehat c_0\operatorname{adj}(I-is\widet R)$.  We have
\begin{equation}\label{tc:adjugate-central}
 (H_q)_A{}^A=(n+2-q)\widehat c_q,\qquad
 \widet\nabla_A(H_q)_B{}^A=0.
\end{equation}
The trace follows by differentiating $\widehat c_0\det(tI-is\widet R)$
at $t=1$.  Each term in the cofactor expansion of the divergence
vanishes by the K\"ahler Bianchi identity
$\widet\nabla_{[A}\widet R_{C]}{}^D=0$.
Since $\widet\Lambda$ is parallel, we may take
$\widet\Delta=\widet\nabla^B\widet\nabla_B$ before contraction.
Thus \eqref{tc:density-difference} follows from
\eqref{introduction-generalized-density}, since the expression in
parentheses reduces to
\[
 \widet\Lambda\widehat c_j+(j-1)\widet\Delta\widehat c_{j-1}
 -j\widet\Delta\widehat c_{j-1}
 =\widet\Lambda\widehat c_j-\widet\Delta\widehat c_{j-1}.
 \qedhere
\]
\end{proof}

To evaluate $D_1$, recall that
$\widehat c_1=-\widehat c_0\tau_1$ and $\tau_1=dd^cu$ for
$u=\log(1+\calO\bfr^{n+2})$ by \eqref{MA-eq}.
Since $\widet\Lambda\tau_1=-\widet\Delta u$, we have
\begin{equation}\label{tc:first-density}
 D_1=\widehat c_0\,\widet\Delta^{n+2}u|_{\calN}
 =\widehat c_0\calV_1=\calV_{\widehat c_0}.
\end{equation}
Here we used \eqref{ambient-laplacian-commutator} in the form
$\widet\Delta(\bfr^q\calO)=q(n+3-q)\bfr^{q-1}\calO+O(\bfr^q)$.
As $\calV_{\widehat c_1}=0$, summing \eqref{tc:density-difference} gives
\[
 \sum_{j=0}^{n+1}\calV_{\widehat c_j}=D_{n+1}.
\]
By Remark~\ref{rem:boundary-W} and \eqref{Lambda-comparison},
$\widet\Lambda^{n+1}c_{n+1}(\widet R)=O(\bfr^2)$.
Thus $D_{n+1}=0$ by \eqref{ambient-laplacian-commutator}, proving
\eqref{top-chern-density-relation}.  By \eqref{tc:total-density}, this
implies \eqref{homogenized-chern-variation}.
\end{proof}

\begin{rem}[The top Chern form]\label{rem:takeuchi-domain-manifold}
Extend $g$ to a Hermitian metric on $\Omega$ and let $\nabla$ and $D$
be the Chern connections of $g$ and $rg$ on $T^{1,0}\Omega$, respectively.
Then the determinant in $\mathcal C$ can be expressed in terms of the
curvature $\Psi_D$ of $D$ as
\[
 (-2\pi)^{-n-1}\det(\omega I-iW)=c_{n+1}(\Psi_D).
\]
To see this, note that the transpose
$D^\top$ is given by $D^\top_UV=D_VU+[U,V]$ for $(1,0)$ vector fields
and $(D^\top)^{0,1}=\bar\pa$.  By~\eqref{olGamma},
\[
 D=\nabla+\pa G\otimes I,\qquad
 D^\top=\overline\nabla-\pa G\otimes I,
\]
where the second identity defines the extension of $\overline\nabla$
to the interior.  Thus $\Psi_{D^\top}^{1,1}=W+i\omega I$, and only
this part contributes to $c_{n+1}(\Psi_{D^\top})$.
Transposition interchanges $a$ and $c$ in $(\Psi_D)_a{}^b{}_{c\bar d}$.
Since the determinant and exterior product alternate the $a$ and $c$
indices, respectively, $c_{n+1}(\Psi_{D^\top})=c_{n+1}(\Psi_D)$.
\end{rem}

\begin{rem}[Variation of the determinant]\label{rem:chern-densities}
For a direct proof of \eqref{homogenized-chern-variation}, we may
fix a flat metric on $K_X$ near $M$ and keep $r_t$ and the connection
fixed off the collar as in Section~\ref{sec-variation-generalized-Q-prime}.
Put $A_t=\omega_t I-iW_t$ and $\varphi_t=\widehat c_0\det A_t$.
Pulling back by the flow $\Xi_t$ with
$\Xi_t(\Omega^\epsilon)=\Omega_t^\epsilon$, we obtain from
\eqref{general-variation}
\[
 \delta_0\mathcal C(\Omega_t)
 =\fp\int_{\pa\Omega^\epsilon}X\iprod\varphi+\fp\int_\Omega\dot\varphi.
\]
Set $P=\widehat c_0\operatorname{adj}A$.  Since $dz^b\wedge W_b{}^a=0$,
comparing coefficients in the adjugate identity for $sI-iW$ gives
\[
 dz^b\wedge P_b{}^a=dz^a\wedge\beta,\qquad
 \beta=\sum_{j=0}^n\omega^{n-j}\wedge\widehat c_j(W).
\]
In the collar the Bianchi identities give $d^\nabla P=0$ and $d\beta=0$.
By \eqref{dotW-local-formula},
$\dot A_a{}^b=i\bar\pa^\nabla(\pa^\nabla\dot G_a{}^b-\dot G_a\,dz^b)$,
so Jacobi's formula gives
\[
 \dot\varphi=P_b{}^a\wedge\dot A_a{}^b
 =dd^c\bigl(P_b{}^a\,\dot G_a{}^b-\dot G\,\beta\bigr).
\]
The primitive extends by zero to the interior.  As in
\eqref{tc:adjugate-central}, $\nabla_aP_b{}^a=0$.  Thus
\eqref{lp-ibp-covariant}, \eqref{eq:top-flux-e4} and \eqref{unified-moving-boundary-residue} give
\[
 \fp\int_\Omega\dot\varphi
 =\lint_\Omega\dot G\,\omega\wedge\beta
 =-\fp\int_{\pa\Omega^\epsilon}X\iprod(\omega\wedge\beta).
\]
The two boundary terms thus leave only
$\varphi-\omega\wedge\beta=c_{n+1}(W)$.  By Remark~\ref{rem:boundary-W},
$c_{n+1}(W)=O(r)$, so
\begin{equation}\label{tc:initial-variation}
 \delta_0\mathcal C(\Omega_t)
 =\int_M X\iprod c_{n+1}(W)
 =-\lint_\Omega\dot G\,c_{n+1}(W)=0.
\end{equation}
\end{rem}

\section{Variation densities and ambient curvature}
\label{sec-ambient-contractions}

We use the formulas for $\calV_{\tau_j}$ to determine all linear
relations among the densities for $\tau_1$-free monomials in dimension 7.

\subsection{Formulas in arbitrary dimension}\label{subsec-trace-contractions}

Put $P_j=\widet\Lambda^j((i\widet R)^j)$, so that
$\tr P_j=\widet\Lambda^j\tau_j$.  Since $\widet\Lambda$ is parallel,
it commutes with $\widet\nabla$ and $\widet\Delta$.  For $2\le j\le n+1$,
substituting $\tau_j'=j(i\widet R)^{j-1}$ in
Theorem~\ref{thm-introduction-generalized-variation} gives
\begin{equation}\label{eq:trace-contractions}
 \calV_{\tau_j}=\widet\Delta^{n+2-j}
 \bigl(\tr P_j+j\widet\Delta\tr P_{j-1}
 -j^2\widet\nabla^B{}_A(P_{j-1})_B{}^A\bigr)\Big|_{\calN}.
\end{equation}
For $j=2,3$ this simplifies to
\begin{equation}\label{eq:low-traces}
 \begin{aligned}
 \calV_{\tau_2}&=2\calV_1-2\widet\Delta^n\|\widet R\|^2,\\
 \calV_{\tau_3}&=3\widet\Delta^n\|\widet R\|^2
                  +\widet\Delta^{n-1}\tr P_3\qquad(n\ge2),
 \end{aligned}
\end{equation}
where restriction to $\calN$ is understood.

Indeed, $\tr P_2=-2\|\widet R\|^2+O(\bfr^{2n})$ since the other
contraction is quadratic in the Ricci tensor, which is $O(\bfr^n)$
by \eqref{MA-eq}.  The K\"ahler Bianchi identity gives
\[
 \begin{aligned}
 \widet\nabla_A(P_1)_B{}^A&=\widet\nabla_B\tr P_1,\\
 \widet\nabla_A(P_2)_B{}^A&=\tfrac12\widet\nabla_B\tr P_2
   +i\widet\Lambda^2(\widet R_B{}^A\wedge\widet\nabla_A\tau_1).
 \end{aligned}
\]
For $j=2$, $\tau_2'=2i\widet R$ is linear in the curvature.
The $\tau_1$-free reduction applies to $F$ in $\calV_F$, so we must
retain $(\tau_2')_A{}^A=2\tau_1$.  Thus the last two terms of
\eqref{eq:trace-contractions} contribute
\[
 (2-4)\widet\Delta^{n+1}\tr P_1\big|_{\calN}=2\calV_1
\]
by \eqref{tc:first-density}.
Here $\widet\Delta$ lowers the order of vanishing in $\bfr$ by one, so
$\widet\Delta^{n+1}\tr P_1|_{\calN}$ is determined by the term of order
$\bfr^{n+1}$ in the ambient scalar curvature
$\tr P_1=-(n+2)\bfr^{n+1}\calO+O(\bfr^{n+2})$.

For $j=3$, write $\tau_1=\bfr^n E$.  By \eqref{wtRAB},
$\bfr_A\widet R_B{}^A=\bfr^B\widet R_B{}^A=0$, so
\[
 \widet\nabla^B(\widet R_B{}^A\wedge\widet\nabla_A\tau_1)
 =\bfr^n\widet\nabla^B(\widet R_B{}^A\wedge\widet\nabla_A E).
\]
Thus the last two terms in parentheses in \eqref{eq:trace-contractions}
give $-\tfrac32\widet\Delta\tr P_2+O(\bfr^n)$.
The error terms vanish on $\calN$ after the indicated Laplacians
by \eqref{ambient-laplacian-commutator}.

\subsection{Linear relations in dimension 7}
\label{subsec-quartic-square}

Takeuchi \cite{Take24} proved that the generalized total
$Q$-prime curvatures indexed by partitions of $n$ are algebraically
independent.  For $n=3$, the $\tau_1$-free monomials of degree at most
four are $1,\tau_2,\tau_3,\tau_4,\tau_2^2$.  Expanding
\eqref{top-chern-density-relation} in the $\tau_j$ and discarding
terms divisible by $\tau_1$ gives
\begin{equation}\label{eq:quartic-elementary}
 \calV_{\tau_2^2}-2\calV_{\tau_4}
 =-8\calV_1+4\calV_{\tau_2}+\frac83\calV_{\tau_3}.
\end{equation}

\begin{proof}[Proof of Theorem~\ref{thm:quartic-square}]
By \eqref{eq:low-traces} and \eqref{eq:quartic-elementary}, it suffices
to show that a linear relation
\[
 C_1\calV_1+C_2\,\widet\Delta^3\|\widet R\|^2
 +C_3\,\widet\Delta^2\tr P_3+C_4\calV_{\tau_4}=0
\]
with constants $C_j$ forces $C_1=C_2=C_3=C_4=0$.
For a smooth deformation $\Omega_t$ of the ball, choose Fefferman
defining functions $\bfr_t$ smoothly in $t$ with $\bfr_0$ the standard
quadratic form.  Then $\widet R_t=O(t)$, so by \eqref{eq:trace-contractions}
the last three densities are $O(t^2)$, $O(t^3)$ and $O(t^3)$, respectively.
Since $\calV_1$ has nonzero linearization at the sphere
\cite[Thm.~A.3]{HMM},
we have $C_1=0$.

In flat ambient coordinates write $\bfr_t=|\zeta^0|^2 r_t$ in the
Heisenberg chart $z^\alpha=\zeta^\alpha/\zeta^0$, $w=\zeta^4/\zeta^0$.
Motivated by the horizontal curvature formula in \cite{Take24},
we take a real harmonic function $f$ of $z$ alone and set near the origin
\[
 \rho_t=2\operatorname{Re}w-|z|^2+t f,\qquad \Omega_t=\{\rho_t>0\},
\]
cutting off $f$ away from the origin.  In the coordinates $(z,w)$ we have
\[
 (dd^c\bfrho)^{n+2}=k_nJ[\rho]\,\widet\vol
 \quad\text{for }\bfrho=|\zeta^0|^2\rho,
\]
where
\[
 J[\rho]=(-1)^{n+1}\det\begin{pmatrix}
  \rho & \rho_{a}\\ \rho_{\ol b} & \rho_{a\ol b}
\end{pmatrix}
\]
is Fefferman's Monge--Amp\`ere operator \cite{F1} and the indices $a,b$
refer to $z^1,z^2,z^3,w$.  Since $H=(\pa_\alpha\pa_{\bar\beta}f)$
is trace-free, $J[\rho_1]=\det(I-H)=1-\tfrac12\tr(H^2)-\det H$.
Replacing $f$ by $tf$ gives $J[\rho_t]=1+O(t^2)$.  Each factor in
Fefferman's iteration \cite{F1} is therefore $1+O(t^2)$, so we may
take $r_t=\rho_t(1+O(t^2))$.  Hence $\dot\bfr=|\zeta^0|^2 f$.
Since $\dot\bfr$ is independent of $\zeta^4$, no lower index of
$\dot{\widet R}$ or its derivatives can be $4$.  As $0$ pairs only
with $4$, all contractions are horizontal.

We compute the leading terms at the origin using the flat connection.
For a quantity $g$ depending on $t$, we write $\operatorname{Coeff}(g,t^k)$ for the
coefficient of $t^k$ in its Taylor expansion at $t=0$ (componentwise if $g$ is a tuple).
On $\zeta^0=1$ the horizontal part of $i\dot{\widet R}$ is the matrix
$T=(T_\alpha{}^\beta)$ of $(1,1)$-forms
\[
 T_\alpha{}^\beta=\dot{\widet R}_\alpha{}^\beta{}_{\gamma\bar\delta}\,
 \theta^{\gamma\bar\delta},\qquad
 \dot{\widet R}_\alpha{}^\beta{}_{\gamma\bar\delta}
 =\delta^{\beta\bar\epsilon}\,\pa_\alpha\pa_{\bar\epsilon}\pa_\gamma\pa_{\bar\delta} f,
\]
where $\theta^{\gamma\bar\delta}=i\,dz^\gamma\wedge d\bar z^\delta$ and
$\delta^{\beta\bar\epsilon}$ is the inverse of the flat metric
$\delta_{\alpha\bar\beta}=-\pa_\alpha\pa_{\bar\beta}\rho_0$.
Here $n=3$, so the Greek indices run from $1$ to $3$.

To produce a term in $|z^1|^6$ for the three Laplacians, take
$f=\tfrac1{20}\Re\bigl((z^1)^5(\bar z^2)^2\bigr)$.  The only nonzero entries of $T$
are $T_1{}^2=(z^1)^3\theta^{1\bar2}$ and its conjugate $T_2{}^1$.
Thus $\|\dot{\widet R}\|^2=2|z^1|^6$ and
$\operatorname{Coeff}\bigl(\widet\Delta^3\|\widet R\|^2,t^2\bigr)=72$,
so $C_2=0$.

For $C_3$ and $C_4$ we lower the power of $z^1$ by one and add
a harmonic quartic to supply a constant curvature factor.  Take
\[
 f=\tfrac1{12}\Re\bigl((z^1)^4(\bar z^2)^2\bigr)
   +|z^\nu z^3|^2-\tfrac14(|z^\nu|^4+|z^3|^4),\qquad \nu=1,2.
\]
Let $\Lambda_0$ be the flat horizontal contraction.  The nonconstant
part of $T$ has entries $(z^1)^2\theta^{1\bar2}$ and $(\bar z^1)^2\theta^{2\bar1}$
in positions $(1,2)$ and $(2,1)$.  The horizontal block of
$\operatorname{Coeff}(P_3,t^3)$ is $\Lambda_0^3(T^3)$.  To find the
coefficient $\Pi=(\Pi_\alpha{}^\beta)$ of $|z^1|^4$ in this block,
we must pair these entries with a $\theta^{3\bar3}$ term.  The term
in position $(3,3)$ gives zero in the
matrix product.  The one in position $(\nu,\nu)$ contributes twice to
that position and once to the other diagonal entry in the first two rows.
Since $\Lambda_0^3(\theta^{1\bar2}\wedge\theta^{2\bar1}\wedge\theta^{3\bar3})=-6$,
we get
\[
 \Pi=-6\begin{cases}
 \operatorname{diag}(2,1,0)&(\nu=1),\\
 \operatorname{diag}(1,2,0)&(\nu=2).
 \end{cases}
\]
Since $\tr P_4=O(t^4)$, only $P_3$ contributes to the cubic term of
$\calV_{\tau_4}$ in \eqref{eq:trace-contractions}.  As $T$ depends only
on $z^1,\bar z^1$ and $(\pa_1\pa_{\bar1})^2|z^1|^4=4$, we obtain
\[
 \operatorname{Coeff}\bigl((\widet\Delta^2\tr P_3,\calV_{\tau_4}),t^3\bigr)
 =\bigl(4\tr\Pi,16(\tr\Pi-4\Pi_1{}^1)\bigr)
 =\begin{cases}
 (-72,480)&(\nu=1),\\
 (-72,96)&(\nu=2).
 \end{cases}
\]
The $t^3$ coefficient of the relation for $\nu=1,2$ gives
\[
 \begin{pmatrix}-72&480\\-72&96\end{pmatrix}
 \begin{pmatrix}C_3\\C_4\end{pmatrix}=0.
\]
Since the matrix is invertible, $C_3=C_4=0$.
\end{proof}

\section*{Acknowledgments}
The author acknowledges partial support from JSPS KAKENHI Grant Numbers
JP20H00116 and JP26H01995.

\section*{Declaration of generative AI and AI-assisted technologies}
The author completed the first draft of this paper by the end of 2025.
Afterwards the author used OpenAI's Prism and Codex and Anthropic's
Claude Code to reorganize the proofs and the arguments.  The author has
checked all the proofs and takes full responsibility for the content of
the paper.

\end{document}